\documentclass[11pt]{article}
\usepackage[T1]{fontenc}
\usepackage{lmodern,amsmath,amssymb,amsthm,mathtools}
\usepackage[margin=1.05in]{geometry}
\usepackage{microtype}
\usepackage[hidelinks]{hyperref}

\numberwithin{equation}{section}
\newtheorem{theorem}{Theorem}[section]
\newtheorem{proposition}[theorem]{Proposition}
\newtheorem{lemma}[theorem]{Lemma}
\newtheorem{corollary}[theorem]{Corollary}
\makeatletter
\renewenvironment{proof}[1][\proofname]{\par\pushQED{\qed}\normalfont
  \topsep6\p@\@plus6\p@\relax\trivlist\item[\hskip\labelsep
  \bfseries #1\@addpunct{.}]\ignorespaces}{\popQED\endtrivlist\@endpefalse}
\makeatother
\newcommand{\firststep}{\par\smallskip\noindent\textbf{Step~1.}\nobreakspace}
\newcommand{\step}[1]{\par\vspace{0.2cm}\noindent\textbf{Step~#1.}\nobreakspace}
\DeclareMathOperator{\Ric}{Ric}
\DeclareMathOperator{\tr}{tr}
\DeclareMathOperator{\divg}{div}
\DeclareMathOperator{\supp}{supp}
\DeclareMathOperator{\vol}{vol}
\DeclareMathOperator{\Sym}{Sym}
\DeclareMathOperator{\Id}{Id}
\newcommand{\dd}{\,d}
\newcommand{\RR}{\mathbb R}
\newcommand{\CC}{\mathbb C}
\newcommand{\loc}{\mathrm{loc}}
\newcommand{\dist}{\mathcal D'}
\newcommand{\E}{\mathcal E}
\newcommand{\K}{\mathcal K}
\newcommand{\TT}{\mathcal T}
\newcommand{\cH}{\mathcal H}
\newcommand{\ol}{\overline}
\newcommand{\pair}[2]{\langle #1,#2\rangle}
\newcommand{\Mat}{\mathsf M}
\newcommand{\Dir}{\mathcal D}
\title{Scalar-flat metrics, scalar-flat approximation with prescribed microlocal defects, and ADM masses}
\author{Hongyu Chen\thanks{School of Mathematics, Sichuan University,
Chengdu 610064, China. Email: \texttt{hongyu.chern@gmail.com}.}
\qquad Li Ma\thanks{Corresponding author. School of Mathematics and Physics,
University of Science and Technology Beijing, Beijing 100083, China.
Email: \texttt{nuslma@126.com}.}}
\date{December 2026}
\begin{document}
\maketitle
\vspace{-2em}
\begin{abstract}
On a manifold without boundary of dimension at least three, every
complete metric of nonnegative scalar curvature is a uniform relative
limit of complete scalar-flat metrics. This answers a question of Kazdan.
We prove the sharp local lower bound $4R_g\,dV_g$ for the first derivative
energy without assuming derivative bounds. On asymptotically flat
manifolds we characterize the closure at the original decay rate by an
annular curvature condition. For integrable scalar curvature in the ADM
range we attain the minimum total energy while preserving the mass of
each end exactly. We characterize the microlocal defects of approximations
with locally uniformly bounded first derivatives and realize every such
defect with the same mass constraints. Suitable coordinate changes tending to
the identity in $C^1_{\loc}$ remove excess energy locally while preserving the
transverse trace-free defect. We classify the distributional Ricci limits.
\end{abstract}

\smallskip
\noindent\textbf{Keywords.} Scalar curvature, asymptotic flatness, ADM mass,
microlocal defect measures.

\smallskip
\noindent\textbf{2020 Mathematics Subject Classification.} Primary 53C21. Secondary 35S05, 35R01.

\tableofcontents{}

\section{Introduction}
In this paper, we study several issues about metrics of non-negative scalar curvature on complete Riemannian manifolds. Some issues are below. On asymptotically flat manifolds we characterize the closure at the original decay rate by an
annular curvature condition. We extend Gromov's $C^0$ stability theorem to weighted norms on AF manifolds, see Theorems \ref{closure} and \ref{mass}. We characterize the microlocal defects of approximations
with locally uniformly bounded first derivatives and realize every such
defect with the same mass constraints. We solve a problem posed by J.Kazdan, see Theorem \ref{thm:global}. 

Kazdan \cite[p.~234, question~(c)]{Kazdan} asked whether a manifold
carrying complete metrics of positive and of negative scalar curvature
also carries a complete scalar-flat metric. To solve this problem, we start with the given
positive metric and approximate it uniformly on the entire manifold.
This raises two questions. How much oscillation of the first derivatives
is necessary? On an asymptotically flat manifold, does fixing the mass at
infinity restrict the oscillations one can prescribe in the interior?

Throughout, $M$ is a connected smooth manifold without boundary of dimension
$n\ge3$. All metrics are smooth. For a reference metric $g$ we write $R_g$
for the scalar curvature, $\nabla=\nabla^g$, $dV=dV_g$, and
$\Delta_g=\divg_g\nabla^g$. Norms and contractions are taken with respect
to $g$ unless specified otherwise, counting both off-diagonal entries in
the tensor norm. Uniform relative convergence means $\sup_M|g_j-g|_g\to0$.

One of our main results is below.
\begin{theorem}\label{thm:global}
Assume $R_g\ge0$. For every sequence $0<\varepsilon_j<1$ decreasing to zero
there exist scalar-flat metrics $g_j$ satisfying
\begin{equation}\label{eq:relative}
 (1-\varepsilon_j)g\le g_j\le(1+\varepsilon_j)g
 \quad\text{on }M,\qquad
 \sup_j\|\nabla g_j\|_{L^\infty(K)}<\infty
 \quad(K\Subset M).
\end{equation}
They can be chosen so that $\divg_g(g_j-g)$ and $d\tr_g(g_j-g)$ tend
to zero locally uniformly. If $g$ is complete, each $g_j$ is complete.
\end{theorem}

By \eqref{eq:relative}, $d_{g_j}\ge\sqrt{1-\varepsilon_j}\,d_g$, so completeness
passes from $g$ to each $g_j$. Theorem~\ref{thm:global} thus gives the following
answer to Kazdan's question.

\begin{corollary}\label{cor:kazdan}
Every connected manifold without boundary of dimension at least three carrying a complete metric of
positive scalar curvature carries a complete scalar-flat metric arbitrarily close to that metric in
uniform relative norm.
\end{corollary}

Lohkamp's theorem \cite{Negative} supplies a complete metric of negative
Ricci curvature in these dimensions. The positive metric alone suffices
in Corollary~\ref{cor:kazdan}. We give a direct proof in
Sections~\ref{sec:waves} and~\ref{sec:correction}.

Ma \cite{Ma,MaPoisson} studied complete conformal solutions.
On a complete noncompact background with $R_g\ge0$, a positive solution of
$-\frac{4(n-1)}{n-2}\Delta_g v=R_g$ tending to zero at infinity gives
a complete scalar-flat conformal metric \cite[Theorem~1]{MaPoisson}.
For asymptotically Euclidean metrics under the weighted Sobolev
hypotheses of Dilts and Maxwell \cite[Theorem~4.1]{DM}, a scalar-flat
conformal representative with conformal factor tending to one in the
prescribed weighted space exists exactly in the Yamabe-positive case.
A sequence of scalar-flat metrics conformal to $g$ with factors
tending locally uniformly to one would force $R_g=0$, by testing the
conformal equation against compactly supported functions. We change the
conformal class in the lowering step.

By Gromov's stability theorem \cite{Gromov,Bamler}, a smooth locally uniform
limit of scalar-flat metrics has $R_g\ge0$. Wan \cite[Theorem~1.2]{Wan}
proved the converse conjectured by Huneau and Luk \cite[Conjecture~8.10]{HL},
with locally uniform first derivative bounds. For zero target curvature
on an open manifold, Wan's conformal factor may tend to zero at infinity
\cite[Section~4.2]{Wan}. We control it uniformly along an exhaustion.
Thus among smooth complete metrics the uniform relative closure of the
scalar-flat metrics consists exactly of those with $R_g\ge0$.

\paragraph{The cost of approximation.}
Near a point where $R_g>0$, first derivatives cannot converge strongly
in $L^2$ \cite[Section~2]{Wan}. We quantify this loss.

\begin{theorem}\label{thm:energy}
If $R_{g_j}=0$ and $g_j\to g$ locally uniformly, then for every nonnegative
$\phi\in C_c^\infty(M)$,
\begin{equation}\label{eq:lower}
 \liminf_{j\to\infty}\int_M\phi|\nabla g_j|^2\dd V
 \ \ge\ 4\int_M\phi R_g\dd V .
\end{equation}
Set $h_j=g_j-g$. The integrals converge to the lower bound for all such $\phi$ if and only if
\begin{equation}\label{eq:tt}
 \divg_g h_j\longrightarrow0,\qquad d\tr_g h_j\longrightarrow0
 \quad\text{in }L^2_{\loc}.
\end{equation}

If $R_g\ge0$, then for any prescribed sequence $0<\varepsilon_j<1$ decreasing to zero
there exists a sequence of scalar-flat metrics $g_j$ satisfying \eqref{eq:relative}
and attaining equality in \eqref{eq:lower} in the sense that
$$
 \lim_{j\to\infty}\int_M\phi|\nabla g_j|^2\dd V
 =4\int_M\phi R_g\dd V
$$
for every nonnegative $\phi\in C_c^\infty(M)$. If $g$ is complete, each $g_j$ is complete.
\end{theorem}

A scalar-flat sequence converging locally uniformly to $g$ is called \emph{minimizing}
if these full limits hold. Equality for the lower limit alone permits interlacing
with other approximations.

\paragraph{Closure at the original decay rate.}
Uniform relative error alone gives no rate at infinity.
In the asymptotically flat (AF) case we fix $k\ge1$ disjoint ends identified
with $\{x\in\RR^n:r=|x|>\frac{T_0}{2}\}$. Truncation of all ends at $T_0$
leaves a compact core. Write $I$ for the Euclidean metric,
$d=n-2$ and $\omega_{n-1}=\vol(S^{n-1})$. For $0<q\le d$ we let $\mathcal G_q$
denote the smooth metrics satisfying
$$
 |g-I|+r|\partial g|=O(r^{-q})
$$
on each end, using Euclidean norms. For $\mathcal G_0$ we require only
\begin{equation}\label{eq:AF}
 |g-I|+r|\partial g|=o(1).
\end{equation}
All these metrics are complete. For $0\le\alpha<1$ we define $\|a\|_{q,\alpha}$
as the $C^{0,\alpha}$ norm on the domain truncated at $2T_0$ plus the
maximum over the ends of
$$
 \sup_{T\ge T_0} T^q\|a(T\,\cdot)\|_{C^{0,\alpha}(\{1<|y|<2\})}.
$$
We use this norm for functions and components of tensor differences.
Here
$\alpha=0$ means uniform norm. We take closures within
$\mathcal G_q$ and write $\mathcal Z_q=\{g\in\mathcal G_q:R_g=0\}$.

\begin{theorem}\label{closure}
For $0\le q\le d$ and $0\le\alpha<1$, a metric $g\in\mathcal G_q$
belongs to the $\|\cdot\|_{q,\alpha}$ closure of $\mathcal Z_q$ if and only
if $R_g\ge0$ and on every end
\begin{equation}\label{ann}
 \lim_{T\to\infty}T^{q-d}\int_{T<r<2T} R_g\dd V=0 .
\end{equation}
For any errors as in Theorem~\ref{thm:global}, a single sequence
satisfies \eqref{eq:relative} and works for every $0\le\alpha<1$.
For $R_g\ge0$ the condition \eqref{ann} is automatic if $q=0$, $q=d$
or $R_g\in L^1(M,dV)$.
\end{theorem}

For $0<q<d$ a radial metric of strictly positive scalar curvature can
fail \eqref{ann} (Section~\ref{sec:ends}). If $R_g$ is integrable and
$2q>d$, the ADM mass on end $a$ is defined in the fixed coordinates by
$$
 m_a(g)=\frac{1}{2(n-1)\omega_{n-1}}\lim_{T\to\infty}
 \int_{S_T^a}(\partial_i g_{i\ell}-\partial_\ell g_{ii})\,n^\ell\dd S ,
$$
where $n^\ell$ denotes the Euclidean outward unit normal to $S_T^a=\{r=T\}$
and $dS$ its Euclidean area element. Can we keep all $k$ masses and
still attain the minimum total energy?

\begin{theorem}\label{mass}
Suppose $\frac{d}{2}<q\le d$, $g\in\mathcal G_q$, $R_g\ge0$ and
$R_g\in L^1(M,dV)$. For any errors as in Theorem~\ref{thm:global}
there exist $g_j\in\mathcal Z_q$ satisfying \eqref{eq:relative} with
$\|g_j-g\|_{q,\alpha}\to0$ for every $0\le\alpha<1$ and
\begin{align}
 m_a(g_j)&=m_a(g)\qquad (1\le a\le k,\ j\ge1),\label{fixedmass}\\
 \lim_{j\to\infty}\int_M|\nabla g_j|^2\dd V&=4\int_M R_g\dd V .\label{eq:total}
\end{align}
\end{theorem}

In this range the scalar-flat closure in each fixed mass class
with integrable scalar curvature is given by $R\ge0$.
By Theorem~\ref{thm:energy}, \eqref{eq:total} is optimal even without
end conditions.
If $R_g\not\equiv0$, Section~\ref{balance} also realizes the tail of
any sequence of mass vectors converging to that of $g$.
In Theorems~\ref{closure} and~\ref{mass}, bounds $|\partial^\ell(g-I)|=O(r^{-q-\ell})$ for
$2\le\ell\le L$ or all $\ell\ge2$ pass to the approximants with constants
depending on $j$.

\paragraph{Which oscillations are possible?}
The integral in \eqref{eq:total} measures only the size of the first
derivatives. To distinguish two sequences with the same energy we also
record the direction of oscillation and the tensor that oscillates.

Let $\pi:S^*M\to M$ be the unit cosphere bundle, $\iota(x,\xi)=(x,-\xi)$
its antipodal involution, and $\E=\Sym^2 T^*M\otimes\CC$. For each
$(x,\xi)\in S^*M$ define
\begin{align*}
 \K_\xi&=\{A\in\E_x:A(\xi^\sharp,\xi^\sharp)=\tr_g A\},\\
 \TT_\xi&=\{B\in\E_x:B(\xi^\sharp,\cdot)=0,\ \tr_g B=0\}.
\end{align*}

Let $P_\xi:\E_x\to\TT_\xi$ be the orthogonal projection. For $A\in\K_\xi$,
the restriction of $A$ to $\xi^\perp$ is trace-free. Extending this restriction
by zero in the normal direction gives $P_\xi A$.

Suppose $g_j\to g$ locally uniformly and $D_j=\nabla g_j\rightharpoonup0$
in $L^2_{\loc}$. The microlocal defect measure of G\'erard and Tartar
\cite{Gerard,Tartar} records subsequential limits of quadratic pairings of $D_j$
against classical pseudodifferential operators of order zero. Since $D_j$ is a
covariant gradient, the curl constraint forces the measure to have the form
$I_\xi\,d\nu\,I_\xi^*$, where $I_\xi A=\xi\otimes A$. Here $\nu$ is a positive
Hermitian endomorphism-valued Radon measure on $\pi^*\E$. We keep the
directions $\xi$ and $-\xi$ separate. We say that $g_j$ \emph{generates} $\nu$ if the limit
in \eqref{eq:test} holds along the full sequence. We write
$\operatorname{ran}\nu(x,\xi)$ for the range of the Radon--Nikodym density of $\nu$
with respect to $\tr\nu$. Range conditions are understood $\tr\nu$-almost everywhere.

For a Borel set $U\subset M$, the measure $\pi_*\tr\nu$ assigns to $U$ the
total mass of $\tr\nu$ over all unit covectors based in $U$. Replacing $d\nu$
by $P_\xi\,d\nu\,P_\xi$ counts only the energy carried by transverse
trace-free polarizations.

\begin{theorem}\label{thm:main}
Let $g$ be a smooth metric with $R_g\ge0$. A positive Hermitian endomorphism-valued
Radon measure $\nu$ on $\pi^*\E$ is generated by a sequence of scalar-flat metrics
$g_j\to g$ locally uniformly with $\nabla g_j$ uniformly bounded in $L^\infty$ on
each compact set if and only if
\begin{align}
 &\iota_*\nu=\ol\nu,\qquad \operatorname{ran}\nu(x,\xi)\subset\K_\xi,
 \label{eq:real}\\
 &\pi_*\tr\nu=m\,dV,\qquad m\in L^\infty_{\loc}(M),
 \qquad \pi_*\tr(P_\xi\,d\nu\,P_\xi)=4R_g\,dV .
 \label{eq:budget}
\end{align}
Moreover, for every prescribed sequence $0<\varepsilon_j<1$ decreasing to zero, every
such $\nu$ is generated along the full sequence by scalar-flat metrics
satisfying \eqref{eq:relative}. These metrics are complete if $g$ is complete.
If $\operatorname{ran}\nu\subset\TT_\xi$,
one can choose this realization so that both $\divg_g(g_j-g)$ and $d\tr_g(g_j-g)$
converge to zero locally uniformly.
\end{theorem}

Call a measure satisfying \eqref{eq:real} and \eqref{eq:budget}
\emph{admissible}. For a sequence generating $\nu$ as in
Theorem~\ref{thm:main}, minimality is equivalent to
$\operatorname{ran}\nu\subset\TT_\xi$. The next theorem shows that
fixing all the end masses places no further restriction on $\nu$.

\begin{theorem}\label{thm:joint}
Let $g\in\mathcal G_q$ satisfy $R_g\ge0$ and \eqref{ann}. Every admissible
$\nu$ can be realized as in Theorem~\ref{thm:main} with $g_j\in\mathcal G_q$
and $\|g_j-g\|_{q,\alpha}\to0$ for all $0\le\alpha<1$.
Under the hypotheses of Theorem~\ref{mass} one can simultaneously impose
\eqref{fixedmass}. In this mass range, if also $m\in L^1(M,dV)$, one
can arrange that for every bounded continuous $\phi$ on $M$
\begin{equation}\label{eq:tight}
 \lim_{j\to\infty}\int_M\phi|\nabla g_j|^2\dd V=\int_M\phi m\dd V .
\end{equation}
\end{theorem}

For transverse trace-free data we have $m=4R_g$. In the mass range,
taking $\phi=1$ gives \eqref{eq:total} with any admissible choice of
directions and polarizations.

\paragraph{Coordinate changes and Ricci limits.}
For approximations with first derivatives uniformly bounded on compact sets,
suitable coordinate changes remove the excess above $4R_g\,dV$ in the local
energy measures while preserving the transverse trace-free component of the defect.

\begin{theorem}\label{prop:gauge}
Suppose $g_j\to g$ locally uniformly, $R_{g_j}=0$, and $\nabla g_j$ is locally
uniformly bounded in $L^\infty$. Then there exist compactly supported diffeomorphisms
$\Phi_j\to\Id$ in $C^1_{\loc}$ such that $\Phi_j^*g_j$ is minimizing and
$$
 \sup_M|\Phi_j^*g-g|_g\to0,\qquad
 \sup_j\|\nabla(\Phi_j^*g_j)\|_{L^p(K)}<\infty\quad(1<p<\infty,\ K\Subset M).
$$
If $g_j\to g$ uniformly in relative norm, then so does $\Phi_j^*g_j$. Along every
subsequence on which $g_j$ generates $\nu$, the pullback sequence $\Phi_j^*g_j$
generates $P_\xi\,d\nu\,P_\xi$.
\end{theorem}

More generally, Proposition~\ref{prop:invariance} in
Section~\ref{sec:energy} shows that the transverse
trace-free component $P_\xi\,d\nu\,P_\xi$ is invariant under pullback by any sequence
of diffeomorphisms $\Phi_j\to\Id$ in $C^1_{\loc}$ provided both $g_j$ and
$\Phi_j^*g_j$ have locally bounded $H^1$ energy.

Finally, we determine the distributional limits of the covariant Ricci tensors
$\Ric_{g_j}$ with respect to the fixed smooth structure and volume form $dV$ of
$(M,g)$. In a $g$-orthonormal coframe, define the compact orthogonally invariant
convex set of real symmetric matrices
\begin{equation}\label{eq:convex}
 \mathcal C_n=\operatorname{conv}
 \big\{2B^2-\xi^{\otimes2}: |\xi|=|B|=1,\ B\in\TT_\xi\ \text{real}\big\},
\end{equation}
where $B^2$ denotes contraction with the inverse metric.

\begin{theorem}\label{thm:ricci}
Let $g$ be a smooth metric with $R_g\ge0$. The distributional limits of $\Ric_{g_j}$
along minimizing scalar-flat sequences are precisely the tensor fields of the form
\begin{equation}\label{eq:ricmin}
 \Ric_g+R_g Q,\qquad Q(x)\in\mathcal C_n\quad\text{almost everywhere},
\end{equation}
with $Q$ measurable. Every such limit is realized by a sequence satisfying
\eqref{eq:relative}. Under the hypotheses of Theorem~\ref{mass} this sequence
may also be chosen with weighted convergence, fixed end masses and
minimum total energy as in that theorem. For any real symmetric matrix $S$ with eigenvalues
$\lambda_1\ge\cdots\ge\lambda_n$, the support function of $\mathcal C_n$ is given by
\begin{equation}\label{eq:support}
 \max_{Q\in\mathcal C_n}\tr(SQ)=
 2\max_{\substack{b\in\RR^{n-1},\ |b|=1\\ \sum_i b_i=0}}
       \sum_{i=1}^{n-1}\lambda_i b_i^2-\lambda_n .
\end{equation}
In dimension three, the limits in \eqref{eq:ricmin} are precisely
\begin{equation}\label{eq:ricclass}
 \Ric_g+R_g g-2T,\qquad T\ge0,\qquad \tr_g T=R_g ,
\end{equation}
where $T$ is a measurable symmetric two-tensor.
\end{theorem}

In dimension three the second moment of the directional energy determines $T$.
In dimensions $n\ge4$ different polarizations at a single direction can give different
Ricci limits. For scalar-flat approximations with first derivatives uniformly bounded
on compact sets, Proposition~\ref{prop:generalric} classifies the distributional Ricci
limits without assuming minimality. In dimension three, for a sequence generating $\nu$
with $\pi_*\tr\nu=m\,dV$, the pointwise distance of its Ricci limit from the
class \eqref{eq:ricclass} is at most $\frac{1}{\sqrt{2}}\sqrt{R_g(m-4R_g)}$,
with optimal constant.

\paragraph{Two geometries at infinity.}
There is a sharp distinction between the AF metric and a conformal
metric on the same manifold. Under \eqref{eq:AF} and $R_g\ge0$ we can
arrange $\inf R_h>0$ and $h=r^{-2}g$ far out. The resulting ends are
asymptotically cylindrical. In place of the finite total energy in
\eqref{eq:total}, Proposition~\ref{prop:cyl} gives the sharp cost
$4(n-1)(n-2)\omega_{n-1}$ on each unit cylinder segment escaping to infinity.

\paragraph{Related work and method.}
Burnett's conjectures \cite{Burnett} concern high-frequency limits of
vacuum spacetimes. On a time-symmetric slice the vacuum constraint is
$R=0$. Touati \cite[Theorem~2.1 and Remark~2.1]{Touati} constructs
high-frequency vacuum data with varying second fundamental form for
small null-dust data and notes mass convergence under stronger decay.
Here the second fundamental form vanishes and we prescribe each mass
exactly. Lee, Lesourd and Unger \cite[Theorem~1.3]{LLU} obtain harmonic
asymptotics on a distinguished end with small mass error, retaining
control of scalar curvature on compact sets. Jauregui and Lee
\cite[Theorem~2]{JL} give a one-sided mass bound for convergent sequences
under geometric hypotheses in dimension three.

Lohkamp \cite{Lohkamp} lowered scalar curvature by a prescribed positive
function up to small error through arbitrarily small $C^0$ perturbations.
See also Aliouane, Rifford and Theilli\`ere \cite{ART}.
In Wan's construction \cite[Lemma~3.2 and Proposition~3.3]{Wan} a wave
lowering curvature by $a^2$ already has mean squared leading derivative
$4a^2$. Our lower bound follows by integrating the expansion of Brendle
and Marques \cite[Proposition~4]{BM} with two volume densities.

We pair tangential oscillations with coordinate changes at the same
frequency to prescribe the mixed correlations. Splitting each finite
measure into groups of at most two waves keeps the first derivatives
bounded as the number of directions increases. The wave amplitudes
control the residual curvature. On a general manifold we vary this
residual to make a first Neumann eigenvalue vanish and bound the
oscillation of its eigenfunction uniformly along an exhaustion.

On Euclidean ends we solve the conformal equation with limit one.
A truncated flux estimate excludes a fundamental solution at the critical
weight. To see why one ball of positive scalar curvature suffices to
adjust all masses, consider the harmonic functions separating the ends.
Their restrictions to the ball are linearly independent by unique
continuation. We choose the curvature residual so that its leading
effect on the fluxes is given by the Gram matrix of these restrictions.
The resulting parameters tend to zero, leaving the defect unchanged.

We organize the paper as follows. In Sections~\ref{sec:waves} and~\ref{sec:correction} we give the direct
approximation proof. In Sections~\ref{sec:defect}--\ref{sec:realization}
we treat energy, defects, coordinate changes and realization.
In Sections~\ref{sec:ends}--\ref{balance} we prove weighted closure and balance
the masses. We treat
Ricci limits and moving cylinders in Sections~\ref{sec:consequences} and~\ref{sec:af}.

\section{Geometric oscillations}\label{sec:waves}

We mainly follow notations from the book \cite{B87}.
In the notation of \cite[Eqs.~(5), (13)--(16)]{Wan}, differentiation of the two
exponential factors gives, for fixed input $h$ and amplitude $a$,
$$
 \nabla(h_F-h)=2a\cos(2\pi Nx^n)\,\theta^n\otimes
 \big((\theta^1)^{\otimes2}-(\theta^2)^{\otimes2}\big)+O(N^{-1}).
$$
Here $\theta^n=\frac{dx^n}{|dx^n|_h}$ in the $h$-orthonormal coframe.
The contractions of the leading term corresponding to divergence and trace vanish with respect
to $h$, and its squared $h$-norm has period average $4a^2$. To realize general complex
polarizations we allow both
quadratures in the tangential deformation. For Theorem~\ref{thm:global} one real polarization suffices.
We give the calculation for both cases.

\subsection{The foliation formula}

Fix a precompact coordinate patch, a linear coordinate function $t$ with $dt\ne0$, and a smooth
input metric $h$. Write
$$
 b=|dt|_h^{-1},\qquad e_h=b\,dt,\qquad X=b^2\nabla^h t .
$$
Here $b$ is the lapse of the foliation by levels of $t$. Flow along $X$ from a slice. In the
resulting local coordinates we have
$$
 h=b^2dt^2+\gamma,\qquad W=\frac{1}{2b}\gamma^{-1}\partial_t\gamma,\qquad H=\tr W .
$$
The normal is $b^{-1}X$. The first variation of mean curvature and the Gauss equation give
\begin{align*}
 \partial_t H&=-\Delta_\gamma b-b\big(\tr(W^2)+\Ric_h(b^{-1}X,b^{-1}X)\big),\\
 R_\gamma&=R_h-2\Ric_h(b^{-1}X,b^{-1}X)+H^2-\tr(W^2).
\end{align*}
Eliminating the normal Ricci curvature yields
\begin{equation}\label{eq:slice}
 R_h=R_\gamma-H^2-\tr(W^2)-\frac{2}{b}(\partial_t H+\Delta_\gamma b).
\end{equation}

\subsection{A volume-preserving tangential deformation}

Let $U$ be a smooth complex symmetric trace-free matrix on an orthonormal frame of the slices,
normalized by $\tr(UU^*)=1$. We regard it as a complex endomorphism and denote by $U_h$ its
covariant form extended by zero on $X$. Define the real self-adjoint endomorphisms
$$
 E(x,z)=\sqrt{2}\,\Re(e^{iz}U(x)),\qquad
 F(x,z)=\sqrt{2}\,\Re(-i e^{iz}U(x)).
$$
Then $\partial_z F=E$, both have trace zero, and the average of $\tr(E^2)$ over a period is one.
More explicitly,
$$
 \tr(E^2)=1+\Re\big(e^{2iz}\tr(U^2)\big).
$$
The use of $\tr(U^2)$ here, as distinct from $\tr(UU^*)$, permits complex polarizations.

Let $f$ be a real smooth compactly supported function. Keep $X$ orthogonal to the slices with length
$b$ and replace $\gamma$ by
$$
 \gamma_N(Y,Z)=\gamma\left(\exp\left(\frac{2bf}{N}F(x,Nt)\right)Y,Z\right).
$$
Denote the new metric by $h_N$. The definition uses only the foliation and $X$, so the local flow coordinates
used to compute the curvature need not cover the patch. Since $F$ is trace-free,
$\det\gamma_N=\det\gamma$ in flow coordinates, so $H_N=H$ and
$\partial_tH_N=\partial_tH$ identically. Because $t$ is constant along each slice, tangential
derivatives along the leaves do not differentiate the fast phase $Nt$, and hence tangential
derivatives of $\gamma_N-\gamma$ through order two are $O(N^{-1})$. By contrast, differentiating
in $t$ yields
$$
 W_N=W+f E(x,Nt)+O(N^{-1}).
$$
These estimates follow by differentiating the matrix exponential. The derivative of its linear term
contains $2bfE$ and the differentiated terms of degree at least two are $O(N^{-1})$. Applying
\eqref{eq:slice} gives
\begin{align*}
 R_{h_N}&=R_h-f^2-G(x,Nt)+O(N^{-1}),\\
 G(x,z)&=2f\tr(WE(x,z))+f^2\big(\tr(E(x,z)^2)-1\big).
\end{align*}
The function $G$ is a sum of first and second harmonics with zero mean. With $c_n=\frac{4(n-1)}{n-2}$ put
$$
 q(x,z)=2f\tr(WE(x,z))+\frac{f^2}{4}\big(\tr(E(x,z)^2)-1\big),
 \qquad u_N=1+\frac{b^2}{c_nN^2}q(x,Nt).
$$
Then $\partial_z^2q=-G$. The first derivatives of $h_N$ are uniformly bounded, and
$|dt|_{h_N}^2=b^{-2}$. Thus
$$
 -c_n\Delta_{h_N}u_N=G(x,Nt)+O(N^{-1}).
$$
For large $N$ the function $u_N$ is positive. Set
$\widetilde h_N=u_N^{\frac{4}{n-2}}h_N$. Substituting the two expansions
into $R_{\widetilde h_N}=u_N^{-\frac{n+2}{n-2}}(-c_n\Delta_{h_N}u_N+R_{h_N}u_N)$ gives
\begin{equation}\label{eq:localdrop}
 R_{\widetilde h_N}=R_h-f^2+O(N^{-1}).
\end{equation}
Expanding in the original fixed coordinates, using $du_N=O(N^{-1})$, also gives
\begin{equation}\label{eq:tangent}
 \nabla(\widetilde h_N-h)
   =2\sqrt{2}\,f\,\Re\big(e^{iNt} e_h\otimes U_h\big)+O(N^{-1}).
\end{equation}
Indeed the projection onto the slices along $X$ is fixed, so derivatives of this projection are
multiplied by $O(N^{-1})$.

All changes are supported in $\supp f$. For smooth inputs depending
on parameters in a compact ball, with the changes supported in
a fixed compact subset of the chart, the bounds are uniform in the
parameter. Indeed, the derivatives used above are taken on that compact
set, and the tangential frame can be obtained smoothly by Gram--Schmidt
from the coordinate vector fields along the slices.

\section{Global scalar-flat correction}\label{sec:correction}

In the next two subsections assume that $R_g\ge0$ and $R_g\not\equiv0$. Take a smooth compactly
supported function $0\le\rho\le R_g$ with $\rho\ge b_0>0$ on a precompact coordinate ball $B$. Fix a
connected smooth exhaustion
$$
 \ol B\cup\supp\rho\subset\Omega_1\Subset\Omega_2\Subset\cdots,
 \qquad \bigcup_i\Omega_i=M .
$$
In the closed case use the single domain $M$ with no boundary. Set $p=\frac{2n}{n-2}$.

\subsection{One weight for the exhaustion}

In Lemma~\ref{lem:weight} we adapt the construction of a weighted quadratic form from the constants
on individual compact sets in \cite[Lemma~4.4]{Wan}. We choose a weight that also controls
truncations of the eigenfunctions without boundary conditions.
For \eqref{eq:coercive} with fixed $h$, see \cite[Lemma~2.1]{Kazdan}.

\begin{lemma}\label{lem:weight}
There is a smooth function $0<w\le1$ such that for every metric $h$ with $\frac{1}{2}g\le h\le 2g$,
the measure $d\mu_h=w\,dV_h$ has total mass at most one. On each $\Omega_i$, every $v\in
H^1(\Omega_i)$ satisfies
\begin{equation}\label{eq:coercive}
 \int_{\Omega_i}v^2\dd\mu_h
 \le\int_{\Omega_i}(|dv|_h^2+\rho v^2)\dd V_h .
\end{equation}
If $\vol_g(B\cap\{v=0\})\ge\frac{1}{2}\vol_g(B)$, then
\begin{equation}\label{eq:trunc}
 \left(\int_{\Omega_i}|v|^p\dd\mu_h\right)^{\frac{2}{p}}
 \le\int_{\Omega_i}|dv|_h^2\dd V_h .
\end{equation}
\end{lemma}

\begin{proof}
Let $\bar v_k$ be the $g$-average of $v$ over $\Omega_k$, $k\le i$. We have
$$
 |\bar v_k|\vol_g(B)^{\frac{1}{2}}
 \le \|v-\bar v_k\|_{L^2(\Omega_k,g)}
    + b_0^{-\frac{1}{2}}\|\sqrt{\rho}\,v\|_{L^2(B,g)} .
$$
In the presence of the zero set, integrate there to omit the last term and replace $\vol_g(B)$ on
the left by $\frac{1}{2}\vol_g(B)$. The Poincar\'e and Sobolev inequalities on $\Omega_k$ and
comparison of metrics give a constant $C_k\ge1$, independent of $i,h$, for which
$$
 \|v\|_{L^p(\Omega_k,h)}^2
 \le C_k\int_{\Omega_k}(|dv|_h^2+\rho v^2)\dd V_h.
$$
The term $\rho v^2$ can be omitted under the zero set hypothesis.

Put $\Omega_0=\varnothing$. On each layer $\ol\Omega_k\setminus\Omega_{k-1}$ require
$$
 0<w\le\min\left\{1,\left(\frac{2^{-k}}{C_k}\right)^{\frac{p}{2}},
             \frac{2^{-k}}{2^{\frac{n}{2}}\vol_g(\Omega_k)}\right\}.
$$
Since the layers form a locally finite cover of $M$, choosing on a locally finite cover by
precompact open sets positive constants below the bounds of all intersecting layers and gluing via
a smooth partition of unity produces a smooth function $0<w\le1$ obeying this bound on every layer.
Because $\frac{1}{2}g\le h\le2g$ implies $dV_h\le2^{\frac{n}{2}}dV_g$, summing over $k\ge1$
gives $\mu_h(M)\le\sum_{k=1}^\infty 2^{-k}=1$. Since $\frac{2}{p}<1$, summing over
the layers gives
$$
 \|v\|_{L^p(\Omega_i,\mu_h)}^2
 \le\sum_{k\le i}\frac{2^{-k}}{C_k}\|v\|_{L^p(\Omega_k,h)}^2 .
$$
This proves \eqref{eq:trunc}. With the potential included, H\"older's inequality and
$\mu_h(\Omega_i)\le1$ give \eqref{eq:coercive}.
\end{proof}

\subsection{Neumann eigenfunctions with small oscillation}

For $0<\delta\le\frac{1}{2}$ and $0\le s\le1$ define
\begin{equation}\label{eq:drop}
 k_{\delta,s}=R_g-\delta(1-s)\rho+
                         \delta\left(\frac{1}{4}+s\right)w .
\end{equation}
This function is strictly positive even on the zero set of $R_g$. The compactly supported term
supplies positivity of the initial quadratic form. The decaying weight lets us move that form
through zero without a uniform spectral gap.

\begin{proposition}\label{prop:correction}
Suppose a smooth family of metrics $H_s$ on $M$, $0\le s\le1$, satisfies
\begin{equation}\label{eq:path}
 |H_s-g|_g\le\delta,\qquad
 |R_{H_s}-(R_g-k_{\delta,s})|\le\frac{\delta}{8}w .
\end{equation}
There are constants $C_0,\delta_0>0$ depending only on $g,\rho,w,n$ such that, for
$\delta\le\delta_0$, some $s_*\in[0,1]$ and some smooth positive function $u$ satisfy
\begin{equation}\label{eq:u}
 -c_n\Delta_{H_{s_*}}u+R_{H_{s_*}}u=0,\qquad
 1-C_0\delta\le u\le1\quad\text{on }M .
\end{equation}
For a sequence of such families uniformly bounded in $C^1_{\loc}$ as $\delta\to0$, we have
$\|u-1\|_{C^1(K)}\le C_K\delta$ on every compact $K$.
\end{proposition}

\begin{proof}
\firststep We choose the parameter on each domain. Consider the form
$$
 Q_{s,i}(v)=\int_{\Omega_i}\big(c_n|dv|_{H_s}^2+R_{H_s}v^2\big)\dd V_{H_s}
 \qquad(v\in H^1(\Omega_i)).
$$
Since $R_{H_0}\ge\delta\rho-\frac{3}{8}\delta w$ and $c_n\ge\delta$, \eqref{eq:coercive} gives
$$
 Q_{0,i}(v)\ge\frac{5}{8}\delta\int_{\Omega_i}v^2\dd\mu_{H_0}.
$$
On $\ol\Omega_i$, $w$ has a positive minimum, so the first Neumann eigenvalue is positive. At $s=1$
we have $R_{H_1}\le-\frac{9}{8}\delta w$, and $Q_{1,i}(1)<0$. The lowest eigenvalue depends
continuously on $s$. Indeed, add $1+\max_{[0,1]\times\ol\Omega_i}|R_{H_s}|$ to the Rayleigh
quotient. Its numerator and denominator then change by factors tending to one uniformly in $v\ne0$
as the parameter varies.

Choose $s_i$ at which this eigenvalue vanishes. Write $h=H_{s_i}$ on $\Omega_i$. Compactness of the
embedding into $L^2$ gives a minimizer, and its absolute value still minimizes. By Neumann
regularity and the interior Harnack inequality we obtain $u_i\in C^\infty(\ol\Omega_i)$ positive in
the interior. Normalize its maximum on the closure to one. Then
\begin{equation}\label{eq:weak}
 c_n\int_{\Omega_i}\pair{du_i}{d\zeta}_h\dd V_h
 =-\int_{\Omega_i}R_h u_i\zeta\dd V_h
 \quad(\zeta\in H^1(\Omega_i)).
\end{equation}

\step{2} We bound the oscillation of $u_i$ independently of $i$ by De Giorgi--Stampacchia
iteration. Since $\rho\in C_c^\infty(M)$ and $w>0$ is continuous, $C=2+\sup_M\frac{\rho}{w}<\infty$,
and \eqref{eq:drop}--\eqref{eq:path} yield $|R_h|\le\delta\rho+\frac{11}{8}\delta w\le C\delta w$.
Let $m_i$ be a median of $u_i$ on $B$ with respect to $dV_g$. For $\sigma\in\{1,-1\}$ set
$$
 z=\sigma(u_i-m_i),\qquad v=(z-t)_+,\qquad
 A(t)=\mu_h(\{z>t\}\cap\Omega_i),\quad t\ge0.
$$
Then $v$ vanishes on at least half of $B$ in $g$-volume. Taking $\zeta=\sigma v$ in \eqref{eq:weak},
using $0<u_i\le1$ and $|R_h|\le C\delta w$, and applying \eqref{eq:trunc} and H\"older's
inequality, we obtain for both signs
\begin{align*}
 c_n\|v\|_{L^p(\mu_h)}^2
 &\le c_n\int_{\Omega_i}|dv|_h^2\dd V_h\\
 &\le C\delta\int_{\Omega_i}v\dd\mu_h
 \le C\delta A(t)^{1-\frac{1}{p}}\|v\|_{L^p(\mu_h)} .
\end{align*}
For every $b>t$ we have $(b-t)A(b)^{\frac{1}{p}}\le\|v\|_{L^p(\mu_h)}$, whence
$$
 A(b)\le\left(\frac{C\delta}{c_n(b-t)}\right)^p A(t)^{p-1}.
$$
Set $D=\frac{2C\delta}{c_n}2^{\frac{1}{p-2}}$, $t_k=D(1-2^{-k})$, and $\alpha=\frac{p}{p-2}$.
Then $A(0)\le\mu_h(\Omega_i)\le1$, and since $pk-\alpha-\alpha(p-1)k=-\alpha(k+1)$, induction on
$k\ge0$ gives
$$
 A(t_{k+1})\le2^{pk-\alpha}A(t_k)^{p-1}\le 2^{-\alpha(k+1)} .
$$
Letting $k\to\infty$ gives $A(D)=0$. Since $w>0$ and $u_i$ is continuous, $|u_i-m_i|\le D$ on
$\ol\Omega_i$, and $\max_{\ol\Omega_i}u_i=1$ implies
$$
 1-2D\le u_i\le1\quad\text{on }\ol\Omega_i .
$$

\step{3} Set $C_0=\frac{2D}{\delta}=\frac{4C}{c_n}2^{\frac{1}{p-2}}$ and choose
$\delta_0=\min\{\frac{1}{2},\frac{1}{2C_0}\}$, so that $2D=C_0\delta\le\frac{1}{2}$ for all
$0<\delta\le\delta_0$. Take a subsequence $s_i\to s_*$. For
this fixed family the coefficients converge smoothly on compact sets. Interior elliptic
estimates and a diagonal subsequence yield a smooth limit $u$ satisfying
\eqref{eq:u}. On a
closed manifold the first two steps apply directly on $M$.

For the estimate as $\delta\to0$, set $H=H_{s_*}$. In concentric coordinate balls $U\Subset U'$
compactly contained in a chart, the principal coefficients of $\Delta_H$ are uniformly elliptic and
uniformly Lipschitz, and the lower order coefficients are bounded. For $q>n$ the interior estimate
\cite[Theorem~9.11]{GT} gives
$$
 \|u-1\|_{W^{2,q}(U)}\le C_{U,U',q}
 \left(\|u-1\|_{L^q(U')}+\|R_H u\|_{L^q(U')}\right)
 \le C'_{U,U',q}\delta .
$$
The assertion follows by Sobolev embedding and a finite covering.
\end{proof}

In particular $u^{\frac{4}{n-2}}H_{s_*}$ is scalar-flat and lies between
$(1-C_0\delta)^{\frac{4}{n-2}}(1-\delta)g$ and $(1+\delta)g$. Under the local $C^1$ bounds
in Proposition~\ref{prop:correction} the change in first derivatives tends to zero locally uniformly.

\subsection{Proof of Theorem~\ref{thm:global} and Corollary~\ref{cor:kazdan}}

We now construct the family in \eqref{eq:path} directly. On each chart we use a single real tangential polarization.
This will also give the two contraction estimates needed for minimum energy.

\begin{proof}
If $R_g\equiv0$, take $g_j=g$. Otherwise fix $\rho,w$ as above, and first
work at a single $0<\delta\le\delta_0$. Fix, independently of $\delta$,
a locally finite family of real smooth functions $\chi_\ell$, $\ell\ge1$, compactly supported in precompact
coordinate charts, with $\sum_\ell\chi_\ell^2=1$. Such a family is obtained
by dividing an ordinary partition of unity by the square root of its sum
of squares. On the $\ell$-th chart choose $t$ to be the first coordinate
and set
$$
 f_{\ell,s}=\chi_\ell\sqrt{k_{\delta,s}},\qquad
 \sum_\ell f_{\ell,s}^2=k_{\delta,s}.
$$
The amplitudes are smooth even at zeros of $R_g$, by \eqref{eq:drop}.
On each chart use the real matrix
$\frac{1}{\sqrt{2}}\operatorname{diag}(1,-1,0,\ldots,0)$
in a tangential orthonormal frame obtained by Gram--Schmidt for the current
input metric.

Starting with $g$, perform the deformations successively. At step $\ell$
write $h$ for the input and $\widetilde h$ for the output.
Choose the frequency $N=N_\ell$ so large that
\begin{align*}
 |\widetilde h-h|_g&\le 2^{-\ell}\delta,\\
 |R_{\widetilde h}-R_h+f_{\ell,s}^2|&\le 2^{-\ell}\frac{\delta}{8}w,\\
 \left|\nabla(\widetilde h-h)
 -2\sqrt{2}\,f_{\ell,s}\Re(e^{iNt}e_h\otimes U_h)\right|_g
 &\le 2^{-\ell}\delta .
\end{align*}
Here \eqref{eq:tangent} controls the derivative error, and
the metric increment is $O(N^{-1})$ by the exponential formula and
$u_N-1=O(N^{-2})$. All preceding frequencies are fixed, $w$ has a positive minimum
on the support and the input depends smoothly on $s\in[0,1]$. Thus
\eqref{eq:localdrop} and \eqref{eq:tangent} allow one frequency for all $s$.
Changes vanish outside the respective supports. Local finiteness gives
a smooth family $H_s$ on $M$ and summation of the first two inequalities
gives \eqref{eq:path}.

The last inequality gives more information. At all intermediate steps
$|h-g|_g\le\delta$. Each leading tensor $e_h\otimes U_h$ has unit
$h$-norm and vanishes under contraction of the first two or last two
slots with $h^{-1}$. Replacing $h^{-1}$ by $g^{-1}$ therefore costs at
most $C(n)\delta$ in either contraction. On each fixed compact set $K$,
$\sum_\ell |f_{\ell,s}|$ is bounded uniformly in $s,\delta$ by local
finiteness and \eqref{eq:drop}. Consequently
$$
 \sup_s\|\nabla H_s\|_{L^\infty(K)}\le C_K,\qquad
 \sup_s\left(\|\divg_g H_s\|_{L^\infty(K)}
             +\|d\tr_g H_s\|_{L^\infty(K)}\right)\le C_K\delta .
$$
These bounds use no derivative of the amplitudes uniform in $\delta$.

Apply Proposition~\ref{prop:correction}. For each $j$ choose $\delta=\delta_j$
decreasing to zero so that $\delta_j\le\min\{\delta_0,\varepsilon_j\}$ and
$(1-C_0\delta_j)^{\frac{4}{n-2}}(1-\delta_j)\ge1-\varepsilon_j$.
With the corresponding parameter and solution set
$g_j=u^{\frac{4}{n-2}}H_{s_*}$. The conformal change formula gives
$R_{g_j}=0$ and the preceding metric bounds give \eqref{eq:relative}.
The product rule and $\|u-1\|_{C^1(K)}\le C_K\delta_j$ give the
derivative bound and convergence of both contractions to zero. In
particular $\sup_M|g_j-g|_g\le\sqrt n\,\varepsilon_j$ by \eqref{eq:relative}. Finally,
$d_{g_j}\ge\sqrt{1-\varepsilon_j}\,d_g$ and
$d_{g_j}\le\sqrt{1+\varepsilon_j}\,d_g$, so completeness passes to each $g_j$.
In particular, taking $g$ to be the given complete positive scalar curvature
metric and $\varepsilon_1$ arbitrarily small proves Corollary~\ref{cor:kazdan}.
\end{proof}

For comparison, the path needed for existence alone can also be
obtained from \cite[Proposition~3.3]{Wan}. Apply it first with
$k_{\delta,0}$ and retain the endpoint. Starting there, apply it with
$\delta(\rho+w)$ and parameter $t\in[0,1]$. The total prescribed drop is
$k_{\delta,0}+t^2\delta(\rho+w)=k_{\delta,t^2}$. Taking curvature
errors below $\frac{\delta}{16}w$ at each step and metric increments
below $\frac{\delta}{4}$ in the respective input norms gives the bounds
in \eqref{eq:path} with $s=t^2$. Indeed the first output is at most
$(1+\frac{\delta}{4})g$, so the second increment has $g$-norm at most
$(1+\frac{\delta}{4})\frac{\delta}{4}$. The parameter in the proof of
Proposition~\ref{prop:correction} may be taken to be $t$ itself. The
endpoint signs, continuity of the eigenvalue and uniform potential bound
are unchanged. The construction above also controls both contractions.

The conformal class may have to change. On the round product
$S^{n-1}\times\RR$ a uniformly equivalent scalar-flat conformal metric
would give a bounded positive solution of the conformal Laplacian equation.
Its spherical average $v$ would satisfy $v''=\frac{(n-2)^2}{4}v$ on $\RR$,
which has no bounded positive solution.

\section{The scalar curvature identity and the energy bound}\label{sec:defect}

Write $\gamma=g+h$, $D=\nabla h$, and in a $g$-orthonormal frame set
$$
 b_i=D_{kki},\qquad \tau_i=D_{ikk},\qquad J=D_{ijk}D_{jik}.
$$
Thus $b=\divg_g h$ and $\tau=d\tr_g h$. We sum over repeated indices. Let $C=\nabla^\gamma-\nabla$
and let $L$ denote its linear part in $h$. In arbitrary coordinates,
$$
 C^p_{ij}=\frac{1}{2}\gamma^{p\ell}(D_{ij\ell}+D_{ji\ell}-D_{\ell ij}),
 \qquad
 L^p_{ij}=\frac{1}{2}g^{p\ell}(D_{ij\ell}+D_{ji\ell}-D_{\ell ij}).
$$
For $\mathcal Q_{ij}(C)=C^p_{p\ell}C^\ell_{ij}-C^p_{j\ell}C^\ell_{ip}$ we have
\begin{equation}\label{eq:conn}
 (\Ric_\gamma)_{ij}=(\Ric_g)_{ij}+\nabla_p C^p_{ij}-\nabla_j C^p_{ip}+\mathcal Q_{ij}(C).
\end{equation}
The vector field in the divergence formula for $R_\gamma$ is
$$
 V^p=\gamma^{ij}C^p_{ij}-\gamma^{ip}C^j_{ij}
     =\gamma^{ik}\gamma^{p\ell}(\nabla_i h_{k\ell}-\nabla_\ell h_{ik}).
$$
In particular, $V=(b-\tau)^\sharp+O(|h||D|)$ and $C=L+O(|h||D|)$ for $|h|\le\frac{1}{2}$.
With this sign convention the expansion of Brendle and Marques \cite[Proposition~4]{BM}
on each compact set reads
\begin{equation}\label{eq:quadratic}
 R_\gamma-R_g=\divg_g V-\frac{1}{4}|D|^2+\frac{1}{2}J-\frac{1}{4}|\tau|^2
       +O_g\big(|h|(1+|D|^2)\big).
\end{equation}
We have included the background Ricci terms in the error. For later use,
$L^p_{pi}=\frac{1}{2}\tau_i$, $g^{ij}L^p_{ij}=b^p-\frac{1}{2}\tau^p$ and
in an orthonormal frame
$$
 4g^{ij}L^p_{j\ell}L^\ell_{ip}
 =\sum_{i,p,\ell}\big(D_{i\ell p}^2-(D_{\ell ip}-D_{pi\ell})^2\big)
 =2J-|D|^2 .
$$
Hence
\begin{equation}\label{eq:traceQ}
 \tr_g \mathcal Q(L)=\frac{1}{2}\pair{b}{\tau}-\frac{1}{4}|\tau|^2
                    +\frac{1}{4}|D|^2-\frac{1}{2}J .
\end{equation}

\begin{lemma}\label{lem:energy}
Suppose $R_{\gamma_j}=0$ and $\gamma_j=g+h_j\to g$ locally uniformly. If $b_j$ is bounded in
$L^2_{\loc}$, then so is $D_j$. Whenever $D_j$ is bounded in $L^2_{\loc}$,
\begin{equation}\label{eq:identity}
 |D_j|^2-|b_j|^2-|b_j-\tau_j|^2\longrightarrow 4R_g
 \qquad\text{in }\dist(M).
\end{equation}
\end{lemma}

\begin{proof}
We use both the scalar curvature and its volume density, cf.\
\cite[Section~2]{Lee} and \cite[Eq.~(4)]{Wan}. Write $w=\frac{dV_\gamma}{dV}$, so that
$dw=\frac{1}{2}\tau+O(|h||D|)$. For $R_\gamma=0$ multiply \eqref{eq:quadratic} by $4w^\theta$,
where $\theta=0,1$. Since $w^\theta\divg_g V=\divg_g(w^\theta V)-d(w^\theta)(V)$, we obtain
\begin{align*}
 0={}&4R_g+4\divg_g(w^\theta V)-|D|^2+2J-2\theta\pair{b}{\tau}\\
     &+(2\theta-1)|\tau|^2+O_g\big(|h|(1+|D|^2)\big).
\end{align*}
Fix a real $\eta\in C_c^\infty(M)$. Write $e=\|h\|_{L^\infty(\supp\eta)}$
and $E=\int\eta^2|D|^2\dd V$. For any smooth compactly supported $\phi$, two integrations by parts
give
\begin{align*}
 \int\phi(J-|b|^2)\dd V
 &=\int h_{jk}\big((\nabla_j\phi)b_k-(\nabla_i\phi)D_{jik}\big)\dd V\\
 &\quad-\int\phi h_{jk}[\nabla_i,\nabla_j]h_{ik}\dd V .
\end{align*}
Here the covariant derivatives in the commutator act on the tensor before contraction. Taking
$\phi=\eta^2$, so that $\nabla\phi=2\eta\nabla\eta$, and applying Cauchy--Schwarz yields a bound
$O_\eta(e\sqrt E+e^2)$ for the right-hand side. For the divergence term, write
$w^\theta V=(b-\tau)^\sharp+\mathcal R$ with $|\mathcal R|=O_g(|h||D|)$ when $|h|\le\frac{1}{2}$.
Two integrations by parts give
$$
 \int_M \eta^2\divg_g(b-\tau)^\sharp\dd V
 =\int_M\big(\pair{\nabla^2(\eta^2)}{h}-(\Delta_g(\eta^2))\tr_g h\big)\dd V
 =O_\eta(e),
$$
while one integration by parts and Cauchy--Schwarz give
$\big|\int_M\eta^2\divg_g\mathcal R\dd V\big|\le 2\int_M|\eta||\nabla\eta||\mathcal R|\dd V=O_\eta(e\sqrt E)$.
Using $e\sqrt E\le e(1+E)$, we obtain
$$
 \left|\int_M\eta^2\big(|D|^2-2|b|^2+2\theta\pair{b}{\tau}
            +(1-2\theta)|\tau|^2-4R_g\big)\dd V\right|
 \le C_\eta e(1+E).
$$
For $\theta=0$, discarding the nonnegative term $\eta^2|\tau|^2$ and absorbing $C_\eta e_j E_j$ into
the left-hand side once $C_\eta e_j\le\frac{1}{2}$ yields a uniform bound on $E_j$ whenever $b_j$
is bounded in $L^2_{\loc}$. Under a local $L^2$ bound on $D_j$, the right-hand side tends to zero,
and setting $\theta=1$ yields \eqref{eq:identity}. Subtracting the identities for $\theta=0$ and
$\theta=1$ gives
\begin{equation}\label{eq:trace}
 \pair{\tau_j}{b_j-\tau_j}\longrightarrow0\quad\text{in }\dist(M).
\end{equation}
Indeed, arbitrary real tests reduce to squares by $4\phi=(\chi+\phi)^2-(\chi-\phi)^2$,
where $\chi\in C_c^\infty(M)$ equals one near $\supp\phi$.
\end{proof}

\begin{proof}[Proof of Theorem~\ref{thm:energy}]
Fix $\phi\ge0$ as in \eqref{eq:lower}. If the lower limit is finite, take a subsequence attaining
it. On the open set $\{\phi>0\}$ the derivatives are locally bounded in $L^2$. Apply
Lemma~\ref{lem:energy} there with the test $\chi\phi$, where $0\le\chi\le1$ is smooth with compact support in
this set. Since $\chi\phi\le\phi$, the lower limit is at least $4\int\chi\phi R_g\dd V$. Exhausting
$\{\phi>0\}$ gives \eqref{eq:lower}.

If the integrals converge to the lower bound for all such $\phi$, tests equal to one on
compact sets give a local $L^2$ bound. The two squares in \eqref{eq:identity} then give
\eqref{eq:tt}. Conversely, \eqref{eq:tt} bounds $b_j$ in $L^2_{\loc}$, so
Lemma~\ref{lem:energy} gives the claimed convergence.
For $R_g\ge0$, choose $g_j$ in Theorem~\ref{thm:global} so that both contractions
in \eqref{eq:tt} tend to zero locally uniformly. This sequence satisfies \eqref{eq:relative}
and attains the bound in \eqref{eq:lower} for every such $\phi$.
\end{proof}

\section{Microlocal structure}\label{sec:micro}

\subsection{Testing convention}

We identify tensors and their duals using $g$ before complexification. Write $zz^*$ for the
Hermitian square and $\cH=T^*M\otimes\E$. For $|\xi|=1$ put
$$
 I_\xi:\E_x\to\cH_x,\qquad I_\xi A=\xi\otimes A.
$$
We use classical pseudodifferential operators $B$ of order zero acting on $\cH$ with
compactly supported kernels in $M\times M$. We allow complex matrix symbols.
For a weakly null sequence $D_j$ bounded in $L^2_{\loc}(\cH)$, a measure $\nu$
represents the defect of $D_j$ if for every such $B$ with principal symbol
$\sigma_B$,
\begin{equation}\label{eq:test}
 \lim_j \int_M D_j^*(BD_j)\dd V
 =\int_{S^*M}\tr\big(I_\xi^*\sigma_B(x,\xi) I_\xi\,d\nu(x,\xi)\big).
\end{equation}
The pairing on the left is Hermitian. The phase $e^{iNt}$, $N>0$, corresponds to the
positive direction of $dt$. For the factorization of the derivative slots in the spacetime
setting see \cite[Definition~4.1 and Remark~4.2]{HLwave}. Here the full Hermitian pairing
retains the imaginary parts of cross correlations at a given direction.

By \cite{Gerard,Tartar}, after extraction a weakly null sequence bounded in $L^2_{\loc}$
has a positive Hermitian measure $\lambda$ with the pairing $\int\tr(\sigma_B\,d\lambda)$.
For real sequences, conjugation gives $\iota_*\lambda=\ol\lambda$. If a first order system
applied to the sequence converges strongly to zero in $H^{-1}_{\loc}$, its principal symbol
annihilates the range of $\lambda$ (see also \cite{AEL}). Indeed, after localization compose
with an elliptic operator of order $-1$ and test the squared $L^2$ norm. Commutators with
cutoffs tend to zero by compactness into $H^{-1}$.

For weakly null sequences it suffices to test a countable family of operators. Fix a countable
atlas and a compact exhaustion
of each chart. For each compact support take symbols dense in the smooth topology and
use cutoffs on both sides. Finitely many symbol seminorms control the
order-zero norm. Differences of quantizations with the same principal symbol are compact
after localization, as are the smooth kernels off the diagonal. The change of coordinates
formula identifies the local measures \cite[Chapter~XVIII]{Hormander}.

\subsection{The scalar constraint}

\begin{proposition}\label{prop:necessary}
If $g_j\to g$ locally uniformly, $R_{g_j}=0$, and $D_j=\nabla g_j$ is bounded in $L^\infty_{\loc}$
uniformly in $j$, then every subsequential defect measure has the form $I_\xi\,d\nu\, I_\xi^*$ with
\eqref{eq:real} and \eqref{eq:budget}. If $g_j$ is minimizing, then without the $L^\infty_{\loc}$
bound on $D_j$ every subsequential defect measure has the form $I_\xi\,d\nu\,I_\xi^*$ with
$\iota_*\nu=\ol\nu$, $\operatorname{ran}\nu(x,\xi)\subset\TT_\xi$, and $\pi_*\tr\nu=4R_g\,dV$.
\end{proposition}

\begin{proof}
Since $D_j=\nabla h_j$ with $h_j=g_j-g$, the antisymmetric part of $\nabla D_j$ in the first two slots is a curvature
contraction with $h_j$. It tends to zero locally uniformly. Thus the range of the measure is in the
image of $I_\xi$. Because $D_j$ is locally uniformly bounded in $L^\infty$ and $R_{g_j}=0$, the non-divergence terms
in \eqref{eq:quadratic} are bounded in $L^\infty_{\loc}$, and hence precompact in $H^{-1}_{\loc}$
by Rellich--Kondrachov compactness. Thus $\divg_g V_j$ is precompact in $H^{-1}_{\loc}$. Since
$V_j-(b_j-\tau_j)^\sharp=O(|h_j||D_j|)\to0$ in $L^2_{\loc}$, we have
$\divg_g(V_j-(b_j-\tau_j)^\sharp)\to0$ strongly in $H^{-1}_{\loc}$, so
$\divg_g(b_j-\tau_j)^\sharp$ is also precompact in $H^{-1}_{\loc}$. Because
$b_j-\tau_j\rightharpoonup0$ in $L^2_{\loc}$, its distributional limit is zero, and hence
$\divg_g(b_j-\tau_j)^\sharp\to0$ strongly in $H^{-1}_{\loc}$. The principal symbol of this
first-order operator applied to $I_\xi A$ equals, up to a nonzero scalar factor,
$$
 A(\xi^\sharp,\xi^\sharp)-\tr_g A .
$$
This proves the range condition. Since $I_\xi$ is an isometry and $I_{-\xi}=-I_\xi$, the measure
$\nu$ is unique and has the stated reality property. Testing with scalar multipliers gives
$\pi_*\tr\nu=m\,dV$ with $m$ locally bounded.

Write $\xi\odot v=\xi\otimes v+v\otimes\xi$. For $A\in\K_\xi$ the orthogonal decomposition is
\begin{equation}\label{eq:split}
 A=B+\xi\odot v+a\xi^{\otimes2},\qquad
 B=P_\xi A,\quad v\perp\xi,\quad a=\tr_g A .
\end{equation}
The two contractions in \eqref{eq:identity} on $I_\xi A$ are $v+a\xi$ and $v$. Hence
$$
 |I_\xi A|^2-|v+a\xi|^2-|v|^2=|B|^2.
$$
Applying this Hermitian quadratic identity to the positive density of $\nu$ and using
\eqref{eq:identity} gives the last equality in \eqref{eq:budget}. In particular the excess measure
on the base is the projection of $\tr((\Id-P_\xi)d\nu(\Id-P_\xi))$, which by positivity
vanishes if and only if $\operatorname{ran}\nu\subset\TT_\xi$.

If $g_j$ is minimizing, the local energy bound yields a subsequential defect measure without the
$L^\infty_{\loc}$ hypothesis. The curl constraint is unchanged and both contractions in
\eqref{eq:tt} tend strongly to zero in $L^2_{\loc}$, so the range lies in $I_\xi\TT_\xi$ and
$\pi_*\tr\nu=4R_g\,dV$.
\end{proof}

\subsection{A single oscillation}

For $A\in\E_x$ define a measure on the fiber by
\begin{equation}\label{eq:atom}
 \mathcal A(\xi,A)=\frac{1}{2}\big(\delta_\xi AA^*+
                         \delta_{-\xi}\ol A\,\ol A^*\big).
\end{equation}
Its trace mass is $|A|^2$. If $t$ is a real linear phase with $dt\ne0$ in the chosen coordinates,
put $e=\frac{dt}{|dt|_g}$. For $U\in C_c^\infty$ in this chart with values in $\cH$, set
$W_N=\sqrt{2}\,\Re(e^{iNt}U)$. Then $W_N\rightharpoonup0$ and
\begin{equation}\label{eq:wave}
 \lim_{N\to\infty}\int W_N^*BW_N\dd V
 =\frac{1}{2}\int\big[U^*\sigma_B(x,e)U+
             (\ol U)^*\sigma_B(x,-e)\ol U\big]\dd V .
\end{equation}
Indeed, $B(e^{\pm iNt}U)=e^{\pm iNt}\sigma_B(x,\pm e)U+o_{L^2}(1)$.
In local coordinates conjugation translates the full symbol by $\pm Ndt$.
The order-zero bound and rapid Fourier decay of the fixed amplitude give the formula by
dominated convergence. Cross terms with phase $2Nt$ tend to zero. When $U=I_eA$ the
measure in \eqref{eq:test} is $\mathcal A(e,A)\,dV$, since $I_{-e}=-I_e$.
We will also need \eqref{eq:wave} with $U=I_\xi A$ for $\xi$ close to $e$.

\section{Changes of coordinates and minimum energy}\label{sec:energy}

\begin{proposition}\label{prop:invariance}
Let $g'_j=F_j^*g_j$, where the diffeomorphisms $F_j$ tend to the identity in $C^1_{\loc}$.
Suppose that $g_j$ and $g'_j$ converge locally uniformly to $g$ and that both sequences of
first derivatives are locally bounded in $L^2$. If the two sequences generate $\nu$ and
$\nu'$ along the same indices, then
\begin{equation}\label{eq:invariance}
 P_\xi\,d\nu'\,P_\xi=P_\xi\,d\nu\,P_\xi .
\end{equation}
\end{proposition}

\begin{proof}
In a chart write $F_j(x)=x+w_j(x)$ on a smaller open set with compact closure.
For $D_j=\nabla g_j$ and $D'_j=\nabla g'_j$, both weak limits are zero and the curl
constraint gives the factorization in \eqref{eq:test}. The transformation law
$$
 \partial_{ab}F_j^\alpha
 =\Gamma(g'_j)^c_{ab}\partial_cF_j^\alpha
 -(\Gamma(g_j)^\alpha_{\beta\gamma}\circ F_j)
             \partial_aF_j^\beta\partial_bF_j^\gamma
$$
bounds $\partial^2 w_j$ locally in $L^2$, since the Jacobians and inverse Jacobians
are locally uniformly bounded. Let $U_j f=f\circ F_j$ act on coordinate components.
Differentiating the pullback gives
\begin{align*}
 D'_j&=U_j D_j+G w_j+o_{L^2_{\loc}}(1),\\
 (Gw)_{\ell ab}&=g_{kb}\partial_{\ell a}w^k+g_{ak}\partial_{\ell b}w^k .
\end{align*}
Indeed, the factors of $dF_j$ can be replaced by the identity and $g_j\circ F_j$ by $g$
in front of the bounded second derivatives. The background connection terms agree up to
a locally uniform error tending to zero.

We first show that $U_jD_j$ and $D_j$ generate the same defect measure. Cut off $w_j$ in
a slightly larger chart and extend by zero to $\RR^n$, localizing the input by a cutoff
equal to one near the test support and its images. For fixed $j$ write $w=w_j$,
$\mathcal F_t(x)=x+tw(x)$, $\mathcal U_t f=f\circ \mathcal F_t$, and
$b_t=w\circ \mathcal F_t^{-1}$ for $0\le t\le1$, so that $\mathcal U_1=U_j$ in the chart.
Using the operator norm for $Dw$, once $\|Dw\|_\infty<1$ each $\mathcal F_t$ is a diffeomorphism
of $\RR^n$, the norms $\|\mathcal U_t^{\pm1}\|_{2\to2}$ are uniformly bounded, and
$Db_t=(Dw\circ\mathcal F_t^{-1})(\Id+t\,Dw\circ\mathcal F_t^{-1})^{-1}$ satisfies
$$
 \|Db_t\|_\infty\le\frac{\|Dw\|_\infty}{1-\|Dw\|_\infty}.
$$
Let $\Lambda=(-\Delta_{\RR^n})^{\frac{1}{2}}$ and $\mathcal R_i=\partial_i\Lambda^{-1}$.
On $H^1(\RR^n)$, strong $L^2$ differentiation gives $\frac{d}{dt}\mathcal U_t=\mathcal U_t(b_t\cdot\nabla)$
and $\frac{d}{dt}\mathcal U_t^{-1}=-(b_t\cdot\nabla)\mathcal U_t^{-1}$, whence
$$
 \frac{d}{dt}(\mathcal U_t\mathcal R_i\mathcal U_t^{-1})
   =\mathcal U_t[b_t\cdot\nabla,\mathcal R_i]\mathcal U_t^{-1}.
$$
For scalar $b$ we have
$$
 [b,\mathcal R_i]\partial_\ell
 =-(\partial_i b)\mathcal R_\ell+\mathcal R_i[\Lambda,b]\mathcal R_\ell .
$$
The Calder\'on commutator estimate $\|[\Lambda,b]f\|_2\le C_n\|Db\|_\infty\|f\|_2$
\cite[Theorem~6.1, (6.1)]{LS} with $s=1$ and $p=2$ therefore yields
$$
 \|[b_t\cdot\nabla,\mathcal R_i]f\|_2\le C_n\|Db_t\|_\infty\|f\|_2 .
$$
Integrating in $t$ and using density gives
$\|U_j\mathcal R_i U_j^{-1}-\mathcal R_i\|_{2\to2}=o(1)$.

The same conclusion holds for smooth compactly supported matrix multipliers by uniform
continuity, and hence for finite products. Moreover $U_j^*U_j$ on Euclidean $L^2$ is
multiplication by $|\det dF_j^{-1}|=1+o(1)$ uniformly. The fixed volume density and
tensor pairing can be included in the multipliers. Thus all localized tests formed from
multipliers and Riesz transforms have the same limits for $U_jD_j$ and $D_j$.
The first sequence is weakly null since $U_j^*$ converges strongly to the identity on
fixed tests. After extracting defect measures it suffices to test $\chi\mathcal R_{i_1}\cdots\mathcal R_{i_k}\chi'$
with smooth compactly supported matrix multipliers at both ends. Cutting off the
symbol of the entire product of Riesz transforms near zero changes the localized
operator by a smooth kernel. Uniform density of polynomials on the Euclidean unit
sphere, including odd polynomials, then identifies the two measures.

Choose a pseudodifferential operator $P$ of order zero with compactly supported kernel in the chart
and principal symbol $\chi I_\xi P_\xi I_\xi^*$ on $S^*M$, where $\chi$ is compactly supported and
equals one near the support of the test. The principal symbol of $G$ sends $w$ to
$-\xi\otimes(\xi\odot w^\flat)$. Since $P_\xi(\xi\odot w^\flat)=0$, the composition $PG$ has
order at most one, and hence $PGw_j\to0$ in $L^2_{\loc}$ because $w_j\to0$ in $H^1_{\loc}$.
Testing with $P^*BP$ gives \eqref{eq:invariance}, since $I_\xi^*I_\xi=\Id$.
\end{proof}

We next remove the remaining components of the defect. Brendle and Marques
\cite[Proposition~11]{BM} obtain an exact divergence-free condition by a boundary-fixing
diffeomorphism for a $W^{2,p}$-small perturbation on a compact domain, $p>n$.
For our sequences we impose the Bianchi condition asymptotically. Write
$$
 \beta h=\divg_g h-\frac{1}{2}d\tr_g h .
$$

\begin{proof}[Proof of Theorem~\ref{prop:gauge}]
\firststep We first work on a fixed relatively compact smooth domain $\Omega\Subset M$ (or on all
of $M$ without boundary conditions if $M$ is closed) and solve the Dirichlet problem on one-forms
$$
 (\nabla^i\nabla_i-1)X_j^\flat=\beta h_j,\qquad h_j=g_j-g .
$$
The operator $-\nabla^i\nabla_i+1$ is strictly coercive on $H^1_0(\Omega;T^*M)$ (and on
$H^1(M;T^*M)$ in the closed case). Since $\beta h_j$ is bounded in $L^\infty(\Omega)$, elliptic
regularity yields uniform $W^{2,p}(\Omega)$ bounds on $X_j$ for every $1<p<\infty$. Because
$\beta h_j\rightharpoonup0$ weakly in $L^2(\Omega)$, Rellich--Kondrachov compactness and Sobolev
embedding for $p>n$ give $X_j\to0$ in $C^1(\ol\Omega)$. Multiply $X_j$ by a smooth cutoff
supported in $\Omega$ that equals one on a neighborhood of a compact set $K\Subset\Omega$, extend
by zero to $M$, and set $\Psi_j(x)=\exp_x^g X_j(x)$. For large $j$, $\Psi_j$ is a compactly
supported diffeomorphism of $M$ close to the identity in $C^1$. Set $\Phi_j=\Psi_j^{-1}$ and
$k_j=\Phi_j^*g_j-g$.

\step{2} Put $A_j=g_j-\Psi_j^*g$, so that $\Psi_j^*k_j=A_j$. In each fixed coordinate chart inside
the region where the cutoff equals one, Taylor expansion of the exponential map gives
$$
 A_j=h_j-\mathcal L_{X_j}g+o(1)\quad\text{in }W^{1,p},
$$
because the differentiated remainder is controlled pointwise by
$C\|X_j\|_{C^1}(|X_j|+|\nabla X_j|+|\nabla^2 X_j|)$. On this region the identity
$\beta(\mathcal L_Xg)=\nabla^i\nabla_i X^\flat+\Ric_g(X,\cdot)$ yields
$$
 \beta A_j=\beta h_j-\nabla^i\nabla_i X_j^\flat-\Ric_g(X_j,\cdot)+o_{L^p}(1)
 =-X_j^\flat-\Ric_g(X_j,\cdot)+o_{L^p}(1)\longrightarrow0\quad\text{in }L^p,
$$
and $A_j\to0$ uniformly. In local coordinates,
$$
 k_j\circ\Psi_j=(d\Psi_j)^{-t} A_j(d\Psi_j)^{-1}.
$$
Choose open sets $U,V$ with $K\subset U\Subset V$ and the cutoff equal to one
on $V$. In a finite collection of charts covering $\ol U$, differentiation of
this identity gives
$$
 (\beta k_j)\circ\Psi_j=\beta A_j+o_{L^p(U)}(1)
$$
in coordinate components. Indeed, every term involving $\partial^2\Psi_j$ also
contains $A_j$, so its $L^p$ norm tends to zero. The coefficients of $\partial A_j$
converge uniformly to those in $\beta A_j$, and $\partial A_j$ is bounded in
$L^p(U)$. The remaining lower order terms tend uniformly to zero with $A_j$. Since
$\Phi_j(K)\subset U$ for large $j$, the change of variables
$y=\Psi_j(x)$ and the uniform Jacobian bound give
$$
 \|\beta k_j\|_{L^p(K)}
 \le C\|(\beta k_j)\circ\Psi_j\|_{L^p(U)}\longrightarrow0 .
$$

\step{3} Choose an exhaustion $K_m\Subset\Omega_m$ of $M$ by compact sets and smooth precompact
domains, with a cutoff equal to one near $K_m$ at stage $m$. For each fixed $m$, the convergences
above hold as $j\to\infty$. Selecting $m=m(j)\to\infty$ sufficiently slowly (for instance,
requiring at stage $m$ that all $C^1(K_m)$ errors for $X_j,\Psi_j,\Phi_j$, the global relative
metric error $\sup_M|\Phi_j^*g-g|_g$, and the $L^p(K_m)$ norms of $\beta k_j$ for all integers
$2\le p\le m$ are at most $\frac{1}{m}$, and taking $\Phi_j=\Id$ for the finitely many initial
indices), we obtain $X_j\to0$ in $C^1_{\loc}$, $\Psi_j,\Phi_j\to\Id$ in $C^1_{\loc}$,
$\sup_M|\Phi_j^*g-g|_g\to0$, and $\beta k_j\to0$ in $L^p_{\loc}$ for every $1<p<\infty$.
On any fixed precompact chart $U\Subset U'$, once $U'$ lies in the region where the cutoff equals
one, interior $W^{2,p}$ estimates for $(\nabla^i\nabla_i-1)X_j^\flat=\beta h_j$ bound
$\|\nabla^2 X_j\|_{L^p(U)}$ solely in terms of $\|\beta h_j\|_{L^p(U')}$ and
$\|X_j\|_{L^p(U')}$, independently of $m(j)$. Hence $\nabla k_j$ is uniformly bounded in
$L^p_{\loc}$ for every $1<p<\infty$.

\step{4} Write $b'_j=\divg_g k_j$ and $\tau'_j=d\tr_g k_j$. By \eqref{eq:trace}, for every
$\phi\in C_c^\infty(M)$,
$$
 0=\lim_{j\to\infty}\int_M\phi\left(\pair{\tau'_j}{\beta k_j}-\frac{1}{2}|\tau'_j|^2\right)\dd V .
$$
Since $\beta k_j\to0$ in $L^2_{\loc}$ and $\tau'_j$ is bounded in $L^2_{\loc}$, both $\tau'_j$
and $b'_j$ converge strongly to zero in $L^2_{\loc}$. Theorem~\ref{thm:energy} therefore shows
that $\Phi_j^*g_j$ is minimizing. If $g_j\to g$ uniformly in relative norm, pulling back the
two-sided comparison with $g$ and combining with $\sup_M|\Phi_j^*g-g|_g\to0$ gives uniform
relative convergence of $\Phi_j^*g_j$ to $g$.

Fix a subsequence along which $g_j$ generates $\nu$. On any further subsequence
on which $\Phi_j^*g_j$ generates a measure $\nu'$ in the sense of \eqref{eq:test},
Proposition~\ref{prop:necessary} gives $\operatorname{ran}\nu'\subset\TT_\xi$.
Proposition~\ref{prop:invariance} therefore yields
$$
 d\nu'=P_\xi\,d\nu'\,P_\xi=P_\xi\,d\nu\,P_\xi .
$$
Every further subsequence admits such an extraction, so the same limit holds along
the entire chosen subsequence.
\end{proof}

\section{Realization of the defect measure}\label{sec:realization}

Proposition~\ref{prop:necessary} proves necessity in Theorem~\ref{thm:main}. For the converse
we keep the number of waves at a point locally bounded as the number of directions increases.

\subsection{A coordinate perturbation with the same phase}

Use the notation of Section~\ref{sec:waves} for the input $h$, the phase
$t$, the amplitude $f$, the tensor $U_h$ and the output $\widetilde h_N$.
We combine the tangential deformation with a change of coordinates
of the same phase to retain the mixed terms in
\eqref{eq:split}. Write $b_g=|dt|_g^{-1}$ and $e=b_gdt$. Let $Y$ be a smooth compactly supported complex one-form in
the patch. In the original coordinates define
$$
 \Phi_N(x)=x-\frac{\sqrt{2}}{N^2}b_g^2\,\Re(e^{iNt}Y^{\sharp_g}).
$$
Extend the map by the identity. It is a diffeomorphism for large $N$, since in the coordinate image
the perturbation extends by zero to a map of Lipschitz norm less than one on $\RR^n$. It maps the
coordinate domain onto itself. Put $h'=\Phi_N^*\widetilde h_N$. If $f=0$, one may omit the
tangential deformation entirely.

\begin{lemma}\label{lem:packet}
On the union of the two supports, the output satisfies
\begin{align}
 h'-h&=O(N^{-1}),\qquad R_{h'}=R_h-f^2+O(N^{-1}),\label{eq:pass}\\
 \nabla(h'-h)&=\sqrt{2}\,\Re\!\left(e^{iNt}
 \left[2f e_h\otimes U_h+
    e\otimes\big(e\odot h(Y^{\sharp_g},\cdot)\big)\right]\right)
 +O(N^{-1}).\label{eq:phase}
\end{align}
It equals $h$ outside those supports. All errors are uniform for a smooth family of inputs and
amplitudes on a compact parameter ball with a common compact support for the changes.
\end{lemma}

\begin{proof}
Scalar curvature commutes with pullback. In \eqref{eq:localdrop} the displacement changes the smooth
term $R_h-f^2$ by $O(N^{-2})$ and preserves the supremum bound on the error. Moreover,
$$
 d\Phi_N=\Id+O(N^{-1}),\qquad
 \partial^2\Phi_N=\sqrt{2}\,e^{\otimes2}\otimes\Re(e^{iNt}Y^{\sharp_g})+O(N^{-1}).
$$
The derivatives of the two Jacobian factors in the pullback give the second term in brackets in
\eqref{eq:phase}. In the term differentiating $\widetilde h_N$, the phase changes by
$N(t\circ\Phi_N-t)=O(N^{-1})$. Formula \eqref{eq:tangent} therefore gives the first term with the
indicated error. Replacing ordinary derivatives of the difference by $\nabla$ costs $O(N^{-1})$. All
estimates use finitely many derivatives of the fixed data on a compact set.
\end{proof}

The error constants in Lemma~\ref{lem:packet} may depend on the high derivatives of the input.
Below we choose a frequency only after fixing all earlier deformations.

\subsection{Splitting finite measures}

Work first in a Euclidean fiber. For $\xi\in S^{n-1}$ and $A\in\K_\xi$ with $|A|=1$, put
$r(\xi,A)=|P_\xi A|^2$. The set of all such pairs is compact. We use the atom \eqref{eq:atom} in
this fiber.

\begin{lemma}\label{lem:groups}
Let $\sigma$ be a positive Hermitian matrix measure on the sphere satisfying \eqref{eq:real} in the
fiber. Put
$$
 m=\int\tr\,d\sigma,\qquad 4s=\int\tr(P_\xi\,d\sigma\,P_\xi).
$$
Given finitely many continuous matrix tests, there is a convex combination $\sum_l\lambda_l\sigma_l$
agreeing with $\sigma$ on those tests. Each $\sigma_l$ is of the form
\begin{equation}\label{eq:group}
 \sum_{a=1}^{2}\mathcal A(\xi_a,A_a),\qquad
 A_a\in\K_{\xi_a},\qquad
 \sum_a |A_a|^2=m,\qquad \sum_a|P_{\xi_a}A_a|^2=4s .
\end{equation}
A term with zero amplitude may be omitted.
\end{lemma}

\begin{proof}
If $m=0$ take the zero measure. Otherwise divide by $m$. The density with respect to the trace has a
spectral decomposition into Hermitian squares of unit vectors with coefficients summing to one.
Equivalently one may normalize the nonzero columns of its positive square root, weighting by their
squared lengths. These vectors lie in $\K_\xi$. Averaging each atom with its conjugate at the
antipode preserves the measure by \eqref{eq:real}. Thus the vector of test integrals and the moment
$\frac{4s}{m}$ belongs to the convex hull of the corresponding values for unit atoms. Here we take
real and imaginary parts, and the convex hull is compact. A finite convex combination suffices.

Keep this finite list, indexed by $i$, and let $r_i$ be the transverse masses of its unit atoms. Its
probability weights belong to the polytope
$$
 t_i\ge0,\qquad\sum_i t_i=1,\qquad\sum_i t_i r_i=\frac{4s}{m}.
$$
An extreme point has at most two nonzero entries. Otherwise a nonzero variation supported on three
positive entries preserves both equations and is feasible in both signs for a short interval.
Express the weights as a convex combination of extreme points and absorb the square roots of $mt_i$
into the vectors of each extreme point. This gives \eqref{eq:group}.
\end{proof}

In particular, each group prescribes the same curvature decrease even when its atoms
have different transverse masses.

\subsection{Distributing the groups in space}\label{sec:cells}

Let $\nu$ satisfy \eqref{eq:real}--\eqref{eq:budget} and disintegrate it with respect to $dV$ as
$d\nu_x(\xi)\,dV(x)$. This notation includes the density $m(x)$ in $\nu_x$. In particular, for
almost every $x$,
$$
 \int\tr\,d\nu_x=m(x),\qquad
 \int\tr(P_\xi\,d\nu_x\,P_\xi)=4R_g(x).
$$
Fix an exhaustion by compact sets $K_j$ with $K_j\subset\operatorname{int}K_{j+1}$. On a closed
manifold we use $K_j=M$. Use a fixed locally finite atlas of precompact charts whose closures lie in
larger charts. On each chart we may make constant linear changes of coordinates and then
orthonormalize the coframe by Gram--Schmidt in a fixed order with respect to $g$.

For each $j$ choose finitely many pairwise disjoint open coordinate sets $Q$ with compact closure
in such charts. Require
\begin{equation}\label{eq:cells}
 \operatorname{diam}_g Q<\frac{1}{j},\qquad
 \sup_Q |g_{\alpha\beta}-\delta_{\alpha\beta}|<\frac{1}{j},
 \qquad
 \vol_g\left(K_j\setminus\bigcup Q\right)<\frac{1}{j}.
\end{equation}
The middle norm is a matrix norm in coordinates normalized at one point. For instance, cover $K_j$
by finitely many sufficiently small coordinate balls with smooth boundaries. Subtract the closures
of the preceding balls from each ball and discard empty sets. This loses only a null set and the
open differences may be disconnected. The coframe changes and their inverses on cells meeting a
fixed compact set are uniformly bounded in the finite collection of larger charts. The oscillations
of the orthonormalized coframes in those coordinates tend uniformly to zero.

In each such orthonormal coframe let $\sigma_Q$ be the average of $\nu_x$ over $Q$ with respect to
$dV$, and let $m_Q,S_Q$ be the corresponding averages of $m,R_g$. This identifies the fiber spheres
by isometries. Apply Lemma~\ref{lem:groups} with $m_Q,S_Q$ in place of $m,s$. For the tests use the
first $j$ members of a fixed uniformly dense sequence of continuous matrix functions on the
Euclidean sphere. Write the resulting groups as $\sigma_{Ql}$, their weights as $\lambda_{Ql}$.
Partition $Q$, up to a null set, into open sets $Q_l$ with
$$
 \vol_g(Q_l)=\lambda_{Ql}\vol_g(Q).
$$
Cutting by parallel coordinate hyperplanes gives such sets since the volume of a slice is zero. In
each $Q_l$ take a function $\alpha_{Ql}\in C_c^\infty(Q_l)$ with values in $[0,\frac{\pi}{2}]$ equal
to $\frac{\pi}{2}$ on a neighborhood of a compact subset. Choose these subsets so that the total
volume lost in all cells is less than $\frac{1}{j}$. Put
$$
 \psi_{Ql}=\sin\alpha_{Ql},\qquad
 \psi_0=\cos\left(\sum_{Q,l}\alpha_{Ql}\right).
$$
The supports of the angles are disjoint, so $\psi_0^2+\sum_{Q,l}\psi_{Ql}^2=1$.

Transport $\sigma_{Ql}$ back at $x\in Q_l$ by the orthonormal coframe, denoting the result by
$\sigma_{Ql,x}$. Extending each weighted measure by zero off $Q_l$, we have
\begin{equation}\label{eq:approxnu}
 \sum_{Q,l}\psi_{Ql}^2\,d\sigma_{Ql,x}\,dV(x)
 \ \rightharpoonup\ d\nu
\end{equation}
against continuous compactly supported tests on $S^*M$. In fact, fix such a test and a
compact neighborhood $K'$ of the projection of its support. All cells meeting that projection
lie in $K'$ for large $j$, and their masses $m_Q$ are bounded by $\|m\|_{L^\infty(K')}$.
Freeze the test at one point of each cell, using the moving orthonormal coframe.
The maximum error is bounded by $\omega(C_{K'}j^{-1})$ for a common modulus of continuity
$\omega$, by \eqref{eq:cells} and the uniform bounds in the larger charts. The resulting
angular tests form a precompact family by equicontinuity. The supremum $\eta_j$ of their distances
to the set of the first $j$ tests tends to zero by density. For each of these $j$ tests, the volume-weighted
sum over the $Q_l$ agrees exactly with the integral over $Q$ before inserting cutoffs.
The error after summing is therefore at most
$$
 C\big(\omega(C_{K'}j^{-1})+\eta_j+j^{-1}\big),
$$
where $C$ depends on the test, $K'$ and the local bound on $m$. The last term accounts for
the uncovered region and the cutoff losses. This proves \eqref{eq:approxnu} for merely
measurable conditional measures.

\subsection{Choice of the amplitudes}\label{sec:amp}

Suppose first that $R_g\not\equiv0$. Use the data of Section~\ref{sec:correction} and let
$\delta=\delta_j\downarrow0$ be sufficiently small, as specified below. Write $k=k_{\delta,s}$ as in
\eqref{eq:drop}. Thus $k>0$ and $k\to R_g$ locally uniformly, uniformly for $s\in[0,1]$.

For an atom $(\xi,A)$ in a group on $Q_l$, write $A=B+\xi\odot v+a\xi^{\otimes2}$ as in
\eqref{eq:split}. The components of these objects in the cell frame are constant. Choose the linear
phase $t$ whose differential has components $\xi$ in the normalized coordinate coframe. Use one
fixed orthogonal rotation taking the first coordinate covector to $\xi$ to write all components in a
frame beginning with $\xi$. In the patch, normalize $dt$ for the input metric $h$, then orthogonally
project the remaining rotated coordinate covectors and apply Gram--Schmidt in order to obtain an
$h$-orthonormal coframe beginning with $e_h$. Use the same convention with $g$ for $e$. All these operations are smooth
for $h$ close to $g$.

If $B\ne0$, use its tangential matrix divided by $|B|$ for $U$ in the $h$-frame and put
\begin{equation}\label{eq:amp}
 f=\psi_{Ql}\frac{|B|}{2\sqrt{S_Q}}\sqrt{k}.
\end{equation}
Here $S_Q>0$ by \eqref{eq:group}. For $B=0$ put $f=0$. In the $g$-orthonormal coframe
beginning with $e$, let $v_g$ have the same components as $v$ in the rotated
cell coframe beginning with $\xi$. In both cases set
$Y=\psi_{Ql}(v_g+\frac{a}{2}e)$.

If $S_Q=0$, all atoms in the group have $B=0$. Add a purely tangential oscillation with
$f=\psi_{Ql}\sqrt{k}$ and any real unit trace-free tangential polarization. Such a polarization
exists since $n-1\ge2$. Finally take a fixed locally finite square partition of unity
$\sum_r\chi_r^2=1$ by smooth functions compactly supported in coordinate charts. One obtains it by
dividing a partition of unity by the square root of its sum of squares. On each such chart add a
purely tangential oscillation with a fixed coordinate phase, a real unit trace-free tangential
matrix and $f=\psi_0\chi_r\sqrt{k}$. By \eqref{eq:group} and \eqref{eq:amp},
\begin{equation}\label{eq:sum}
 \sum_{\text{all oscillations}}f^2=k .
\end{equation}

We need two uniform bounds. First, on each fixed compact set the sum of the absolute
amplitudes in \eqref{eq:phase} is bounded independently of $j,s$ as long as $|h-g|_g\le\delta$.
Indeed, at a point there are at most two atoms of one group, at most one extra tangential term for
$S_Q=0$, and the terms of a fixed locally finite covering. Moreover, $|A|^2\le m_Q$ and
$|B|\le2\sqrt{S_Q}$. Second, in the cell frame the coefficient in brackets in \eqref{eq:phase}
differs from
\begin{equation}\label{eq:ideal}
 U_{Ql,A}(x)=\psi_{Ql}(x) I_\xi A
\end{equation}
by $o(1)$ uniformly on that compact set and uniformly in $s$. In fact the two coframes differ from
the rotated cell coframe by $O(\delta+\frac{1}{j})$, and
$$
 |B|\left|\sqrt{\frac{k}{S_Q}}-1\right|
       \le2|\sqrt{k}-\sqrt{S_Q}|\longrightarrow0
$$
where $S_Q>0$, since $|B|\le2\sqrt{S_Q}$. By uniform continuity of $\sqrt{R_g}$ on compact sets,
\eqref{eq:cells}, and the uniform convergence $k\to R_g$ on compact sets, this error tends to zero
uniformly on each compact set and uniformly in $s\in[0,1]$. The extra term when $S_Q=0$ likewise
tends uniformly to zero there. The terms containing $\psi_0$ are bounded on
compact sets and supported there on sets of volume tending to zero. We assign zero as their ideal
coefficient. Thus the combined error from replacing all coefficients by the ideal ones tends to zero
in $L^2_{\loc}$, uniformly in the parameters.

\subsection{Choice of frequencies and exact correction}\label{sec:freq}

Enumerate the oscillations of the $j$-th construction by $\ell\ge1$. Starting at $g$, apply
Lemma~\ref{lem:packet} successively. At step $\ell$, take $N_{j,\ell}$ so large that the metric increment,
the curvature error in \eqref{eq:pass}, and the first derivative error in \eqref{eq:phase} are
respectively bounded in $g$-norm by
$$
 2^{-\ell-1}\delta,\qquad 2^{-\ell-4}\delta w,\qquad 2^{-\ell}\delta .
$$
The weight has a positive minimum on the compact support of this step. All prior frequencies have
been chosen and all inputs are smooth in $s$. Thus the same choice works for every $s$. The sum of
metric increments justifies the bound $|h-g|_g\le\delta$ on all intermediate metrics.

We impose an additional finite set of tests at the same step. Let $U_\ell$ be the ideal coefficient in
\eqref{eq:ideal}, or zero for the added oscillations, and let
$$
 W_\ell=\sqrt{2}\,\Re(e^{iN_{j,\ell}t_\ell}U_\ell).
$$
These fields are independent of $s$ and of the intermediate metrics. Use the first $j$ operator
tests in the countable family of Section~\ref{sec:micro}. For each test $B$, require that the
difference between $\int W_\ell^*(BW_\ell)\dd V$ and its single-wave limit be at most $\frac{2^{-\ell}}{j}$.
Require also
$$
 \left|\int W_\ell^* B\left(\sum_{k<\ell}W_k\right)\dd V\right|
 +\left|\int\left(\sum_{k<\ell} W_k\right)^* B W_\ell\dd V\right|
 \le\frac{2^{-\ell}}{j}.
$$
Both conditions hold for sufficiently large $N_{j,\ell}$ by \eqref{eq:wave} and weak convergence,
with all earlier terms fixed. For a fixed test $B$ and all sufficiently large $j$ the two
errors sum to at most $\frac{2}{j}$ over all steps. Only finitely many $U_\ell$ are nonzero
for fixed $j$.

In \eqref{eq:wave} the symbol is evaluated at $\pm e$, with $e$ the normalized differential
of $t_\ell$, whereas $U_\ell=\psi_{Ql} I_\xi A$ uses the cell coframe. On each cell $|e-\xi|\le
C_{K'}j^{-1}$ over a fixed compact support $K'$ of the symbol in the base. Replacing
$\pm e$ by $\pm\xi$ in the symbol costs at most
$$
 \omega_B(C_{K'}j^{-1})\sum_\ell\|U_\ell\|_{L^2(K')}^2
 \le C\,\omega_B(C_{K'}j^{-1})=o(1),
$$
where $\omega_B$ is a modulus of continuity of the symbol. Indeed, the sum of squared amplitudes
is bounded by $m_Q$ on each cell, and these averages are bounded on cells meeting $K'$
by the local $L^\infty$ bound on $m$ on a larger compact set.
After this replacement, the two terms of
\eqref{eq:wave} give exactly the pairing of $I_\xi^*\sigma_B I_\xi$ with the corresponding
weighted atom in \eqref{eq:approxnu}, since $I_{-\xi}=-I_\xi$.
Thus $\sum_\ell W_\ell$ has the desired limits on the countable family of tests.

Only finitely many operations affect a neighborhood of each point. The output $H_{j,s}$ is therefore
smooth in space and parameter, satisfies \eqref{eq:path} by \eqref{eq:sum}, and is locally bounded
in $C^1$ uniformly in $j,s$. By the summable derivative errors and the comparison with
\eqref{eq:ideal}, we have that
$$
 \nabla H_{j,s}-\sum_\ell W_\ell\longrightarrow0\qquad\text{in }L^2_{\loc},
$$
uniformly in $s$. Since $H_{j,s_j}\to g$ locally uniformly for every choice of $s_j$, its covariant
derivatives tend weakly to zero in $L^2_{\loc}$. The same is true of $\sum_\ell W_\ell$.
By density and the local $L^2$ error estimate, \eqref{eq:test} holds for
$\nabla H_{j,s_j}$ with the prescribed $\nu$ for every choice of $s_j$.

Apply Proposition~\ref{prop:correction} and put $H_j=H_{j,s_j}$ for the selected metric,
$g_j=u_j^{\frac{4}{n-2}}H_j$. We can choose $\delta_j$ in advance so that
$$
 \delta_j\le\min\{\delta_0,\varepsilon_j\},\qquad
 (1-C_0\delta_j)^{\frac{4}{n-2}}(1-\delta_j)\ge1-\varepsilon_j .
$$
Since $u_j\le1$, we have $g_j\le H_j\le(1+\delta_j)g$. The lower bound on $u_j$
in \eqref{eq:u} gives $g_j\ge(1-\varepsilon_j)g$. Thus $g_j$ is complete whenever
$g$ is complete. The constants in the metric comparison depend only on $g,\rho,w,n$.
The local first derivative bounds may also depend on the essential supremum of $m$
on a larger compact set. Since $u_j-1=O_K(\delta_j)$ in $C^1(K)$,
$$
 \|\nabla(g_j-H_j)\|_{L^\infty(K)}=O_K(\delta_j).
$$
The measure is unchanged, and $R_{g_j}=0$.

When $\operatorname{ran}\nu\subset\TT_\xi$, we have $m_Q=4S_Q$, so every term in \eqref{eq:group}
has $v=a=0$. All waves, including the auxiliary tangential ones, are then transverse and trace-free
with respect to their respective input metrics $h$. Since $|h-g|_g\le\delta_j$ and the number of
waves supported at any point of $K$ is bounded independently of $j$, the $g$-contractions of their
leading derivatives are $O_K(\delta_j)$. Combining this with the summable $O(N^{-1})$ derivative
errors (totaling at most $\delta_j$) and the conformal correction bound
$\|\nabla(g_j-H_j)\|_{L^\infty(K)}=O_K(\delta_j)$ yields the locally uniform convergence of
$\divg_g(g_j-g)$ and $d\tr_g(g_j-g)$ to zero claimed in Theorem~\ref{thm:main}.

If $R_g\equiv0$, the groups have only coordinate parts. Take $w=1$, $0<\delta_j\le\varepsilon_j$ and
$k=0$. Omit all added waves and use only the diffeomorphisms of Lemma~\ref{lem:packet}. Each
pullback preserves zero scalar curvature, so no conformal correction is required. The same frequency
selection proves \eqref{eq:test}. This proves Theorem~\ref{thm:main}. The tests imposed on
the frequencies involve only the ideal coefficients. We use this fact
next to let the curvature decrease vary with the end masses.

\section{The obstruction at infinity and the choice of oscillations}\label{sec:ends}

We turn to Theorems~\ref{closure}, \ref{mass} and~\ref{thm:joint}.
Use the end coordinates of the introduction. In the next three sections
$\rho\ge1$ is a smooth radius equal to $r$ far out, $p=\frac{4}{n-2}$
and $c=c_n=(n-1)p$. The first task is to identify what a weighted
limit detects about the scalar curvature of the background.

\subsection{Necessity of the annular condition}

Write $\mathcal S(g)=R_g\,dV_g$, a signed density. For $g=I+b$ close to $I$ in value, in end coordinates one has
\begin{equation}\label{dens}
 \mathcal S(g)=\big(\mathcal L b+\partial_i V^i+E\big)\,dx,\qquad
 \mathcal L b=\partial_i\partial_\ell b_{i\ell}-\Delta b_{ii},
 \quad |V|\le C|b||\partial b|,\quad |E|\le C|\partial b|^2 .
\end{equation}
Indeed, in the connection formula for Ricci curvature, put the factor $\sqrt{\det g}\,g^{ij}$
inside the two derivatives of the Christoffel symbols. Differentiating the factor contributes
quadratic first derivatives, and the linear part of the resulting flux is the ADM integrand
before contraction with the normal. This also follows from the divergence formula in
\cite{Lee}. More precisely, $V$ is a sum of terms $A(b)\partial b$ with $A$ smooth and
$A(0)=0$. Only the divergence is differentiated. No bound for $\partial^2 b$ is needed to test
this identity. If $2q>d$, the nonlinear boundary flux vanishes at infinity and the quadratic
error is integrable. Thus integrability of $R_g$ gives the stated mass limits.

For a smooth limit of scalar-flat metrics Gromov's stability theorem \cite{Gromov,Bamler}
gives $R_g\ge0$. For $q>0$ test \eqref{dens} against a smooth nonnegative annular cutoff
$\zeta(\frac{x}{T})$ equal to one for $T\le r\le2T$. Subtract the identity for a fixed
scalar-flat approximant $g_j$. Two integrations by parts on the linear term and one on the
remainder give
$$
 T^{q-d}\int_{T<r<2T}R_g\dd V_g
 \le C\|g-g_j\|_{q,0}+C(g,g_j)T^{-q}.
$$
Take $T\to\infty$ first and then $j\to\infty$. At $q=0$ the same test applied to $g$ alone
gives $o(1)$. At $q=d$ the total scalar curvature is finite when nonnegative, since the flux
is bounded and $E$ is integrable. This proves necessity and the endpoint assertions. For all
$0<q<d$, integrability suffices for \eqref{ann}.

For $0<q<d$ the metric
$$
 g=\big(1+(1+|x|^2)^{-\frac{q}{2}}\big)^p I \quad\text{on }\RR^n
$$
is a counterexample to omitting \eqref{ann}. In fact the negative Euclidean Laplacian of the added function is
$q[n+(d-q)|x|^2](1+|x|^2)^{-\frac{q}{2}-2}$.
The scalar curvature is positive, and the left hand side of \eqref{ann} is bounded below by a
positive constant for large $T$. Its scalar curvature is not integrable. In contrast, in any
strictly weaker positive weight $q'<q$ condition \eqref{ann} holds for this example.

At $q=d$ the mass is already continuous for the weighted uniform norm.
For metrics $g,g'$ with existing flux limits,
$$
 |m_a(g')-m_a(g)|\le C\limsup_{T\to\infty}
 T^d\sup_{T<r<2T}|g'-g|.
$$
To see this, average the difference of the fluxes against $\frac{1}{T}\zeta(\frac{r}{T})\,dr$
with $\zeta\in C_c^\infty(1,2)$ of integral one. One integration by parts gives a kernel of
size $O(T^{-2})$. Even at this endpoint \eqref{fixedmass} asks for more than continuity. We
use end fluxes in fixed charts and make no additional coordinate invariance claim for weak
decay classes.

\subsection{Preparing the mass parameters}

We first suppose $R_g\not\equiv0$. Assume $R_g\ge0$ and \eqref{ann}, and
choose a ball $B$ in the interior of the core, enlarging the latter
if necessary, with $\inf_B R_g>0$. Let $\psi_1,\ldots,\psi_k$ be smooth
real functions supported compactly in $B$. We specify them in
Section~\ref{balance}. Write
$$
 P_t=\sum_{b=1}^k t_b\psi_b,\qquad t\in\RR^k,\quad |t|\le t_0,
$$
where $t_0$ is small enough that $R_g-P_t$ is positive on $B$.
In these sections $t$ is the vector of flux parameters. The linear
phases of Section~\ref{sec:realization} will be indexed separately.
For weighted closure alone we take $t=0$.

\subsection{Smoothing the distant end}

For $q>0$ and $r>2T_0$, define the following average over Euclidean similarities.
\begin{equation}\label{average}
 g^\epsilon(x)=\int O^\top g(\lambda O x)O\dd\mu_\epsilon(\lambda,O),
 \qquad \int\lambda^{-d}\dd\mu_\epsilon=1 .
\end{equation}
Here $\mu_\epsilon$ is a smooth probability density supported where $|\log\lambda|+\|O-I\|\le
C\epsilon$ on $\RR_+\times SO(n)$. Choose smooth bumps in this neighborhood on either side of
$\lambda=1$ and mix them to obtain the normalization. On every rescaled compact annulus this
averaging is a smoothing operator with smooth matrix kernel and derivatives bounded to any
fixed order by constants depending on $\epsilon$. Indeed the map
$(y,\lambda,O)\mapsto(y,\lambda Oy)$ is a submersion, since dilation and rotations span the
radial and tangent directions. Integration of a smooth compactly supported density in local
product coordinates proves the kernel assertion. In particular
\begin{equation}\label{smooth}
 |g^\epsilon-g|\le C\epsilon r^{-q},\quad
 |\partial g^\epsilon|\le Cr^{-q-1},\quad
 |\partial^l(g^\epsilon-I)|\le C_{\epsilon,l} r^{-q-l}.
\end{equation}
For the first estimate use the small rotation on $g-I$ and the first derivative bound on the
segment, which stays in a comparable annulus. The second follows by differentiating once
before averaging.

The flux of $O^\top g(\lambda O x)O$ at $T$ equals $\lambda^{-d}$ times that of $g$ at
$\lambda T$. Thus \eqref{average} preserves each existing mass exactly. Moreover for $2q>d$
and $R_g\in L^1$ the smoothed end has integrable scalar curvature. In fact the scalar density
coefficient of $g^\epsilon$ is
\begin{equation}\label{linearavg}
 \int \lambda^2 (R_g\sqrt{\det g})(\lambda O x)\dd\mu_\epsilon
       +O_\epsilon(r^{-2q-2}).
\end{equation}
The linear operator $\mathcal L$ commutes with the average with the indicated $\lambda^2$
factor. For the averaged divergence in \eqref{dens}, integrate one derivative onto the
rescaled smooth kernel, gaining $r^{-1}$ against $V=O(r^{-2q-1})$. For $b=g^\epsilon-I$, the
bound $|\partial V|\le C(|\partial b|^2+|b||\partial^2 b|)$ and \eqref{smooth} control the
remaining terms. The first term is integrable by change of variables. This argument applies at
fixed $\epsilon$ and requires no uniform higher derivative bounds as $\epsilon\to0$.

Take $\epsilon_j\downarrow0$ and $A_j\to\infty$. On each end let $B_j$ equal $g$ up to $4A_j$
and $g^{\epsilon_j}$ from $8A_j$ out, with a fixed smooth rescaled cutoff in between. At $q=0$
instead use $I$ from $8A_j$ out. The resulting metrics are uniformly comparable to $g$,
approach $g$ in $\|\cdot\|_{q,\alpha}$ for every $\alpha<1$ by interpolation on annuli, and
have uniform first-order end bounds. For $q=0$ the first-order errors there tend to zero as
$A_j\to\infty$. In the mass problem $B_j$ always has the given masses and integrable scalar
curvature.

\subsection{Prescribing the defect before the correction}

Take $0\le\chi_j\le1$ equal to one on the core and through $r=A_j$,
zero past $2A_j$, using a fixed rescaled cutoff. Write
$\Omega_L$ for the domain truncated at $r=L$ on every end.
We need the following compactly supported version of the construction
in Section~\ref{sec:realization}.

\begin{proposition}\label{prop:joint}
Let $\nu$ be admissible. For each $j$ there is a smooth family $H_{j,t}$
equal to $B_j$ off $\supp\chi_j$, satisfying uniformly for $|t|\le t_0$
\begin{align}
 &\|H_{j,t}-B_j\|_{q,\alpha}=o(1)\quad(0\le\alpha<1),\qquad
 \sup_{j,t}\|\nabla H_{j,t}\|_{L^\infty(K)}<\infty\quad(K\Subset M),\label{H}\\
 &F_{j,t}:=\mathcal S(H_{j,t})
   =(1-\chi_j^2)\mathcal S(B_j)+(P_t+e_{j,t})\,dV,\label{F}
\end{align}
where $\supp e_{j,t}\subset\supp\chi_j$ and
$|e_{j,t}|\le j^{-1}\min\{\rho^{-n-3},A_j^{-2}\}$.
For every $t_j\to0$, $H_{j,t_j}$ generates $\nu$. If
$\operatorname{ran}\nu\subset\TT_\xi$, both contractions in \eqref{eq:tt}
converge to zero locally uniformly for these metrics.
If $2q>d$ and $m\in L^1(M,dV)$, the measures
$|\nabla H_{j,t}|^2\,dV$ are bounded and tight, uniformly in $j,t$.
\end{proposition}

\begin{proof}
\firststep Choose the cells of Section~\ref{sec:cells} for the exhaustion
$K_j=\ol\Omega_{\frac{A_j}{2}}$, with all cell closures in $\Omega_{A_j}$.
We take $A_j$ increasing sufficiently fast. Use a fixed square partition
of bounded multiplicity for the auxiliary waves, obtained from finitely
many charts on the core and dilates of a finite cover on dyadic annuli.
Fix $\sigma_j>0$ so small that
$$
 \sigma_j\vol_g(\Omega_{2A_j})\le j^{-1},\qquad
 \sigma_j\le\frac{1}{4j}\min_{\ol\Omega_{2A_j}}\{\rho^{-n-3},A_j^{-2}\}.
$$
In Section~\ref{sec:amp} replace $\sqrt{k}$ by
$$
 \chi_j\sqrt{R_g-P_t+\sigma_j}.
$$
Leave the coordinate amplitudes $Y$ unchanged. Their supports are
inside $\{\chi_j=1\}$. All amplitudes are smooth in $t$, only finitely
many are used, and the sum of the squared lowering amplitudes is now
$\chi_j^2(R_g-P_t+\sigma_j)$.

Start at $B_j$, which equals $g$ throughout the wave region.
Apply Lemma~\ref{lem:packet} successively. At fixed $j$ the errors in
\eqref{eq:pass} and \eqref{eq:phase}, summed in absolute value, can
be made arbitrarily small uniformly on the parameter ball. In
particular, require the sum of the $g$-norms of all metric increments
to be at most $\delta_j\le j^{-1}$ pointwise, with $\delta_j$ as small
as needed below. This controls every intermediate metric uniformly in $t$.
Take the sum of the derivative errors to be at most $j^{-1}$
pointwise and in $L^2(M,dV)$. The new scalar curvature on the wave
region is
$$
 (1-\chi_j^2)R_g+P_t-\chi_j^2\sigma_j
$$
up to an arbitrarily small error, since $\chi_j^2P_t=P_t$.
Take the volume ratio to $g$ sufficiently close to one compared to
$1+\sup_{\ol\Omega_{2A_j}} R_g$ and the desired error on this compact
set. This gives \eqref{F} with the stated bound.

\step{2} Put $M_j=\sum_Q m_Q{\bf1}_Q$. The sum of the norms of the
leading derivatives in \eqref{eq:phase} is at most
\begin{equation}\label{eq:tailwaves}
 C\left(\chi_j\sqrt{R_g-P_t+\sigma_j}+\sqrt{M_j}\right).
\end{equation}
Indeed, the number of nonzero terms at a point is bounded, their
tangential amplitudes have the prescribed sum of squares, and the two
coordinate amplitudes in a group have squared norms bounded in sum by
$C m_Q$ by \eqref{eq:group}. Comparing the intermediate metrics with
$g$ costs a uniform factor. The bound is uniform on each fixed compact
set, and finite on the full wave region at fixed $j$, independently of
the frequencies once the error bounds hold. Interpolating there with
an arbitrarily small uniform metric error gives \eqref{H}. It suffices
to require weighted error at most $j^{-1}$ at exponent $1-\frac{1}{j}$.
All annuli meeting the support have bounded scale for fixed $j$.

\step{3} Impose the finite operator tests of Section~\ref{sec:freq}
when choosing the frequencies. The ideal coefficients \eqref{eq:ideal}
are independent of $t$. On a fixed compact set, for every $t_j\to0$
the comparison of the actual and ideal transverse amplitudes on the
cells uses
$$
 |B'|\left|\sqrt{\frac{R_g-P_{t_j}+\sigma_j}{S_Q}}-1\right|
 \le 2\left|\sqrt{R_g-P_{t_j}+\sigma_j}-\sqrt{S_Q}\right|=o(1)
$$
for $S_Q>0$, where $B'=P_\xi A$ is the transverse part of the atom.
If $S_Q=0$ the auxiliary transverse amplitude tends uniformly to zero
there. The remaining auxiliary waves have vanishing local $L^2$ norm by
the cutoff losses in Section~\ref{sec:cells}. The frame comparison and
the cross-term estimates in Section~\ref{sec:freq} now give
\eqref{eq:test}. In the transverse trace-free case all coordinate
amplitudes vanish. Contraction in each input metric gives zero in the
leading term. The uniform metric errors and \eqref{eq:tailwaves} give
the assertion about the two contractions.

\step{4} Suppose $2q>d$ and $m$ is integrable. Then $4R_g\le m$.
The square of \eqref{eq:tailwaves} is uniformly integrable at infinity
in the sense of tightness. In fact, $\sigma_j\vol_g(\Omega_{2A_j})\to0$,
$P_t$ has fixed compact support, and for every compact $K$
$$
 \int_{M\setminus K^{(1)}} M_j\dd V\le \int_{M\setminus K}m\dd V ,
 \qquad K^{(1)}=\{x:d_g(x,K)\le1\}.
$$
Every cell meeting the domain of integration on the left misses $K$
by \eqref{eq:cells}. On each whole cell the integral of $M_j$ equals
that of $m$. Finally $\|\nabla B_j\|_2^2=O(A_j^{d-2q})$ by the first
derivative bounds beyond $4A_j$. Together with the $L^2$ errors of
Step~1 this proves tightness and boundedness.
\end{proof}

\subsection{Uniform estimates on the scalar density}

We record estimates for $t=t_j\to0$. Put $F_j=F_{j,t_j}$. There exist a function $f_j$ and a
vector field $V_j$ (relative to $g$) such that
\begin{align}
 \langle F_j,\varphi\rangle&=\int (f_j\varphi+V_j\cdot d\varphi)\dd V_g,\label{split}\\
 \rho^{q+2}|f_j|+\rho^{q+1}|V_j|_g&\le C,\qquad
 \|\rho^2 f_j\|_\infty+\|\rho V_j\|_\infty\longrightarrow0 .\label{scaled}
\end{align}
Indeed, on $r\ge A_j$ use \eqref{dens} for $B_j$, retaining also the linear term as a
divergence, and differentiate the cutoff $1-\chi_j^2$ at a cost $O(r^{-1})$. Divide all
coordinate densities by the fixed volume density. The rest is \eqref{F}. For $q=0$ the end
contributions vanish beyond $8A_j$.

If $q>0$, for every $T_j\to\infty$ and every smooth test $\zeta$ supported on a fixed compact
annulus in one end, we have
\begin{equation}\label{weak}
 T_j^{q-d}\langle F_j,\zeta(\frac{x}{T_j})\rangle\longrightarrow0 .
\end{equation}
In the first term of \eqref{F} replace $\mathcal S(B_j)$ by $\mathcal S(g)$. Integrating twice
in the linear part costs $O(\|B_j-g\|_{q,0})$ after scaling, and the two nonlinear remainders
cost $O(T_j^{-q})$. The cutoff has uniformly bounded derivatives in the rescaled chart
wherever it varies. The remaining integral tends to zero by nonnegativity and \eqref{ann},
covering by finitely many dyadic annuli. This is the step that uses the annular hypothesis.

For $2q>d$ put $E_j=F_{j,t}-P_t\,dV_g$ and let $\eta_a$ be smooth, zero off end $a$, equal to
one far out. On that end use a smooth radial cutoff $\zeta_T$, equal to one up to $T$ and zero
after $2T$, with derivatives of order $l$ bounded by $C_l T^{-l}$. Assume $R_g\in L^1$ in the
following flux assertions. Uniformly in $|t|\le t_0$,
\begin{align}
 \langle E_j,\eta_a\rangle&=o(1),\label{total}\\
 \sup_{T\ge T_0}|\langle E_j,\eta_a\zeta_T\rangle|&=o(1)
 \quad\text{if } q=d .\label{crit}
\end{align}
For \eqref{total}, fix $j$ large. On end $a$, $\eta_a(1-\chi_j^2)=1$ wherever
$B_j\ne g$. Integrate the difference of \eqref{dens} for $B_j$ and $g$ over
$4A_j<r<L$ and let $L\to\infty$. The inner fluxes agree since $B_j=g$ up to
$4A_j$. The limiting outer fluxes agree for the linear term by \eqref{average}
and vanish for the divergence remainders. The quadratic errors contribute
$O(A_j^{d-2q})$, and the discarded $g$-tail tends to zero in $L^1$ as $j\to\infty$.
The full densities are integrable by \eqref{linearavg}.

For \eqref{crit} integrate the linear difference twice against $\zeta_T$. The error is at most
$C\|B_j-g\|_{q,0}T^{d-q}$, and the nonlinear errors are $O(A_j^{d-2q})$ uniformly. The inner
cutoff is fixed. Its derivative is disjoint from $\supp(B_j-g)$ for large $j$. The error
$e_{j,t}$ contributes $o(1)$ in both formulas.

\section{Weighted correction at infinity}\label{sec:weighted}

For the correction on a general manifold we used a Neumann problem and
varied the lowest eigenvalue. Here we fix the limit of the conformal factor
at one on every end. The parameters in the curvature residual will remain
available for the flux equations.

Write $\Dir$ for the completion of $C_c^\infty(M)$ in the norm $\|dw\|_{L^2(g)}$. We use
\begin{equation}\label{hardy}
 \|\rho^{-1}w\|_2+\|w\|_{\frac{2n}{n-2}}\le C\|dw\|_2.
\end{equation}
To see this, on each end integrate along each radial ray to infinity and use Cauchy--Schwarz
with $\int_r^\infty s^{1-n}\,ds$. This controls $L^2$ on a fixed annulus by the exterior
gradient norm. A compact-domain Poincar\'e inequality with that annulus as anchor controls the
remaining core. The Euclidean Hardy and Sobolev inequalities on cutoff ends and compact
Sobolev on the core now give \eqref{hardy}. Only uniform comparability is used.

Set $H=H_{j,t}$ and write $\mathcal B_H(v,w)=c\int\langle dv,dw\rangle_H\,dV_H$. We solve
\begin{equation}\label{eq}
 \mathcal B_H(v,\varphi)=-\langle F_{j,t},(1+v)\varphi\rangle,\qquad u=1+v .
\end{equation}
By \eqref{split}--\eqref{scaled} and \eqref{hardy}, the bilinear form of $F_{j,t}$ on $\Dir$
has norm $o(1)+O(|t|)$, uniformly for small $t$, by the product rule. In particular the
operator on the left after moving the $v$ term is uniformly coercive. For $2q>d$ we have also
\begin{equation}\label{dual}
 \|E_j\|_{\Dir^*}=o(1).
\end{equation}
In fact, for the decomposition \eqref{split} at parameter $t$, the two norms $\|\rho
(f_j-P_t)\|_2$ and $\|V_j\|_2$ tend to zero since $\int_{A_j}^\infty r^{n-3-2q}\,dr\to0$ and
the core error is arbitrarily small. In this range there is a unique solution $v\in\Dir$ with
$\|dv\|_2\le C(|t|+o(1))$ by Lax--Milgram. In general we first solve on the domains $\Omega_L$
truncated at $r=L\ge16A_j$ with $v=0$ on the outer spheres. At fixed $j,t$ all coefficients
are smooth, so these solutions are smooth. In the energy range their zero extensions converge
in $\Dir$ to the global solution as $L\to\infty$, by coercivity and density.

\subsection{A uniform estimate, including the Newtonian weight}

We give the details since the second derivatives of $H$ on the oscillating region have no
uniform bound. All assertions in this subsection are for any $t_j\to0$ (take $t_j=0$ outside
the mass problem). First let $0<q\le d$. For the solutions just constructed on the truncated
domains we claim
\begin{equation}\label{weighted}
 \sup_{L\ge16A_j}\ \sup_{\Omega_L}\rho^q|v|\longrightarrow0 .
\end{equation}

\paragraph{Local compactness.} On a fixed core patch or on a fixed annulus after rescaling by $T_j\to\infty$,
consider a uniformly bounded family of smooth solutions $z$ of
\begin{equation}\label{local}
 \int A\,Dz\cdot D\varphi
 =\int \big[f(\lambda z+\beta)\varphi+
 V\cdot D((\lambda z+\beta)\varphi)\big].
\end{equation}
Here $A$ tends uniformly to a smooth positive definite matrix field, $f,V$ are uniformly
bounded and $\lambda,\beta$ are bounded constants. We absorb signs and volume densities in
these coefficients. Finite sums of such right hand sides work as well. We also allow a smooth
outer boundary with zero Dirichlet values. On smaller patches we claim uniform $W^{1,s}$
bounds for each finite $s>1$.

Testing with $\eta^2 z$ and absorbing terms linear in $Dz$ gives a local $W^{1,2}$ bound up to
the boundary. To increase $s$ to $s'>s$, write
$-\divg(A Dz)=\divg G+h$ with $G=-V(\lambda z+\beta)$ and
$h=f(\lambda z+\beta)+\lambda V\cdot Dz$. For $w=\eta z$,
$$
 -\divg(A Dw)=\divg(\eta G-zA D\eta)
 +\eta h-G\cdot D\eta-A Dz\cdot D\eta.
$$
The divergence data are bounded in $L^\infty$ and the scalar data in $L^s$, hence the right
hand side is bounded in $W^{-1,s'}$ if $\frac{1}{s'}>\frac{1}{s}-\frac{1}{n}$ by Sobolev
duality.

In a small ball or a flattened half-ball, freeze the smooth limiting coefficient at the center
to a constant $A_0$. Use the whole-space or half-space bound
$$
 \|w\|_{W^{1,s'}}\le C\|(1-\divg A_0 D)w\|_{W^{-1,s'}}
$$
for the localized function with zero boundary values. A linear change reduces to $A_0=I$. In
the whole space the estimate follows by representing the datum as a sum of an $L^{s'}$
function and a divergence of an $L^{s'}$ field and applying the standard Fourier multiplier
theorem to $(1-\Delta)^{-1}$ and its derivatives through order two.

In the half-space extend $w$ oddly. The odd extension of the datum acts on the odd part of a
test function, which has zero boundary trace, with the same norm bound up to a constant. This
proves the estimate there as well. The added zeroth order term is bounded and
$C\|A-A_0\|_\infty\|Dw\|_{s'}$ is absorbed by choosing the patch small and then $j$ large.
These are a priori estimates on smooth solutions. Iterate finitely many times on nested
patches. A dilation fixes spheres with radii tending to a positive finite limit. This proves
local uniform compactness, including at the outer spheres.

\paragraph{Rescaling at a maximum.}
Suppose \eqref{weighted} fails. Pass to a sequence of truncations and points $x_j$ realizing
$a_j=\max\rho^q|v|\ge a_0>0$. Set $z_j=\frac{v}{a_j}$. On compact subsets, \eqref{local}
applies with $\lambda=1$ and $\beta=\frac{1}{a_j}$, since $H\to g$ locally uniformly. The
right hand side tends to zero by \eqref{scaled} and the local gradient bounds. Every local
limit is a $g$-harmonic function bounded by $\rho^{-q}$, hence zero by the maximum principle.
Thus $T_j=\rho(x_j)\to\infty$ in one fixed end after extraction.

Set $Z_j(y)=T_j^q z_j(T_j y)$. On annuli away from the origin,
$|Z_j(y)|\le |y|^{-q}$. Pass to $\frac{L_j}{T_j}\to l\in[1,\infty]$.
The principal matrices converge uniformly to $cI$. In \eqref{local} the normalized scalar and
vector densities are scaled by $T_j^{q+2}$ and $T_j^{q+1}$ respectively (using coordinate
densities), and
$\lambda=T_j^{-q}$, $\beta=\frac{1}{a_j}$. The terms containing $\lambda$ vanish by the local
gradient bound. The part with $\beta$ tends to zero by \eqref{weak}. Consequently a
subsequence converges to a harmonic function $Z$ on $0<|y|<l$ with $|Z(y)|\le |y|^{-q}$, zero
at the outer sphere if $l<\infty$. There is a point of norm one with $|Z|=1$ by the choice of
$x_j$ and boundary compactness. This excludes $l=1$.

For $q<d$ the singularity is removable. One can test the distributional Laplacian using a
cutoff at scale $s\downarrow0$, with error $O(s^{d-q})$. The maximum principle gives a
contradiction for finite $l$ and also for $l=\infty$ by decay.

\paragraph{The critical weight.}
For $q=d$ the same cutoff applied to tests vanishing at zero has error $O(s)$, so $\Delta Z$
is a multiple of $\delta_0$. To exclude that multiple use $\zeta(y)=\zeta_0(8|y|)$, with
$\zeta_T(x)=\zeta_0(\frac{|x|}{T})$ the cutoff in \eqref{crit}. Test the equation for $z_j$ by
$\varphi_j=\eta_a\zeta(\frac{x}{T_j})$ on this end, extended by zero, with $\eta_a$ as above.
The term $\frac{\langle F_{j,t_j},\varphi_j\rangle}{a_j}$ tends to zero by \eqref{crit} and
$t_j\to0$. Moreover $\|dz_j\|_2\to0$ by \eqref{dual} and coercivity. Since $|d\varphi_j|\le
\frac{C}{\rho}$, \eqref{hardy} gives $\|\varphi_j z_j\|_{\Dir}\to0$, so the other potential
term tends to zero as well. The contribution of $d\eta_a$ on the left tends to zero. Rescaling
the remaining term has factor $T_j^{n-2-q}=1$ and yields
$$
 c\int_{\RR^n}\nabla Z\cdot\nabla\zeta=0 ,
$$
where the integrand is supported inside the limit domain and away from the origin. Since
$\langle\Delta Z,\zeta\rangle=-\int\nabla Z\cdot\nabla\zeta$ and $\zeta(0)=1$, the point mass
is zero. Thus the singularity is removable also at $q=d$. This proves \eqref{weighted}.

\paragraph{The unweighted case.}
For $q=0$, use a fixed $0<b<d$ and apply the subcritical contradiction just proved to
$\frac{v}{A_j^b}$ with weight $b$. In the equation for this function the linear potential is
still $F_{j,0}$, but the forcing is $\frac{F_{j,0}}{A_j^b}$. The forcing satisfies
\eqref{scaled} with weight $b$ and even its weighted bounds tend to zero. Outside the core
error it is supported in $A_j\le r\le8A_j$, and for the core error use $|e_{j,0}|\le
j^{-1}A_j^{-2}$. Indeed, on normalizing by $a_j=\sup \frac{\rho^b|v|}{A_j^b}\ge a_0$ in a
hypothetical failure, we find that the rescaled linear term has coefficients $T_j^2 f_j,T_j
V_j$ tending to zero by \eqref{scaled} at weight zero. The forcing coefficients have the
additional multiplier $\frac{1}{a_j}(\frac{T_j}{A_j})^b$, bounded on rescaled annuli meeting
the support. Both terms fit \eqref{local}. Hence $\sup_{\Omega_L}(\frac{\rho}{A_j})^b|v|=o(1)$
uniformly in the truncation. This controls the region $r\ge A_j$.

Inside, $\chi_j=1$ and only the core error is present. If $S$ is the supremum of $|v|$ on the
inner domain, its Laplace equation has right hand side bounded by $Cj^{-1}A_j^{-2}(1+S)$.

The zero-Dirichlet inverse there maps $L^\infty$ to $L^\infty$ with norm at most $CA_j^2$
uniformly for the metrics $H$. Indeed with $s=\frac{2n}{n-2}$, testing $-\Delta_H w=f$ by
$(w-a)_+$ gives
$$
 (b'-a)|\{w>b'\}|^{\frac{1}{s}}
 \le C\|f\|_\infty|\{w>a\}|^{1-\frac{1}{s}}\qquad (b'>a\ge0)
$$
by \eqref{hardy}. Iterating at $a_i=D(1-2^{-i})$ gives
$\sup w\le D=C'\|f\|_\infty|\Omega_{A_j}|^{1-\frac{2}{s}}$. Indeed,
for $Y_i=\frac{|\{w>a_i\}|}{|\Omega_{A_j}|}$ the recursion is
$Y_{i+1}\le \big(\frac{C}{C'}\big)^s2^{s(i+1)}Y_i^{s-1}$, so $Y_i\le 2^{-\frac{si}{s-2}}$ for
large $C'$. Apply also to $-w$. Volume is $O(A_j^n)$. Subtracting the harmonic extension of
the boundary data gives $S\le o(1)+Cj^{-1}(1+S)$. This proves \eqref{weighted} for $q=0$ as
well.

\subsection{Passing to infinity and regularity}

For each sufficiently large $j$ pass to a smooth local limit as $L\to\infty$ by elliptic
estimates at fixed $j$. In the energy range this is the solution in $\Dir$. In all cases $v_j$
tends to zero at infinity, using the extra $b$-estimate for $q=0$. For all sufficiently large
$j$ we have $1+v_j>0$. The corrected metric
\begin{equation}\label{new}
 \widehat g_j=(1+v_j)^p H_{j,t_j}
\end{equation}
is scalar-flat by \eqref{eq} and uniformly comparable to $g$.

The local estimates for \eqref{local}, now applied to $T^q v_j(T\,\cdot)$ without
normalization, give bounded $W^{1,s}$ norms on fixed smaller annuli uniformly for large $j,T$.
This follows for arbitrary sequences $T\to\infty$ and on fixed compact sets. Sobolev embedding
for arbitrarily large finite $s$ and interpolation with \eqref{weighted} give
$\|v_j\|_{q,\alpha}\to0$ for every $\alpha<1$. By \eqref{H} and the product rule the same
convergence holds for $\widehat g_j-g$. On fixed compact sets the metrics $H$ are uniformly
Lipschitz with uniformly bounded scalar curvature by \eqref{F}. In fact the latter tends
uniformly to zero there for $t_j\to0$. Local interior $W^{2,s}$ estimates for the equation
$-c\Delta_H v_j=-R_H(1+v_j)$ give $v_j\to0$ in $C^1$ on compact sets. Thus the claimed local
gradient bound for $\widehat g_j$ holds.

On each far end, at fixed $j$ and $q>0$, the scaled coefficients $H(T\,\cdot)-I$ and $T^2
R_H(T\,\cdot)$ have norms $O_j(T^{-q})$ in all fixed derivative orders by \eqref{smooth}.
Interior estimates on rescaled annuli give $\partial^l v_j=O_j(r^{-q-l})$ for every $l$. If
$q=0$ the exterior is Euclidean and $v_j$ is harmonic with $O_j(r^{-b})$ decay. This proves
membership in the required AF class.
\subsection{The defect after correction}

Since $v_j\to0$ in $C^1_{\loc}$ and \eqref{H} holds,
$\nabla(\widehat g_j-H_{j,t_j})\to0$ locally uniformly.
Consequently Proposition~\ref{prop:joint} gives the prescribed $\nu$
and preserves the contraction conclusion for transverse trace-free
data. Taking $t_j=0$ proves the sufficiency in Theorem~\ref{closure}
and the weighted realization in Theorem~\ref{thm:joint} for
$R_g\not\equiv0$. For closure alone one may take, in each fiber, the
orthogonal projection $P_\xi$ divided by its rank, integrated against
normalized spherical measure and multiplied by $4R_g\,dV$. This is
admissible since $\dim\TT_\xi=\frac{n(n-1)}{2}-1>0$.

If $R_g\equiv0$, closure follows by taking the constant sequence.
For general admissible data, $P_\xi\,d\nu\,P_\xi=0$. Use only the
coordinate waves in the cells of Proposition~\ref{prop:joint}, starting
at $g$ itself. This is the last case of Section~\ref{sec:realization}.
The diffeomorphisms are supported in $\Omega_{A_j}$, so the metrics
remain scalar-flat with unchanged ends. The interpolation argument
in Step~2 of the proof of Proposition~\ref{prop:joint} gives weighted
convergence.
The same tests give $\nu$. In the mass range with $m$ integrable,
Step~4 of that proof applies with $M_j$ alone. Thus testing first on compact
sets and then using tightness gives \eqref{eq:tight}.
This also proves all fixed-mass assertions in this case.

We may relabel subsequences to impose \eqref{eq:relative} since
$\|\cdot\|_{q,0}$ controls the uniform relative norm. It remains to
choose the parameters for $R_g\not\equiv0$ and to check the total energy.

\section{Balancing the end masses}\label{balance}

Assume $2q>d$, $0\le R_g\in L^1(M,dV)$ and $R_g\not\equiv0$.
We now specify the functions $\psi_b$ in Section~\ref{sec:ends}.
Our aim is to change the $k$ fluxes independently by varying the curvature
residual in $B$. We describe the choice before applying the construction,
so the parameter ball and the functions do not depend on $j$.

\subsection{Harmonic functions and fluxes}
To construct a harmonic function for end $a$, find $\Phi_a-\eta_a\in\Dir$ with
\begin{equation}\label{harmonic}
 \mathcal B_g(\Phi_a,w)=0\qquad(w\in\Dir).
\end{equation}
This follows by Lax--Milgram, since $d\eta_a$ has compact support. The $\Phi_a$ are smooth.
Their restrictions to $B$ are linearly independent. Indeed, a combination vanishing on $B$
vanishes everywhere by unique continuation for the smooth Laplace operator \cite{Aronszajn}.
The corresponding combination of the $\eta_a$ would belong to $\Dir\subset
L^{\frac{2n}{n-2}}$, which forces each coefficient to vanish because every end has infinite
volume. For a nonnegative smooth bump $\theta$ supported in $B$ and positive on a smaller
ball, set $\psi_b=\theta\Phi_b$. Then
$$
 \Mat_{ab}=\int_M\theta\Phi_a\Phi_b\dd V_g
$$
is positive definite by the same argument. Shrink $t_0$ to ensure the required positivity margin for $R_g-P_t$.

For $|t|\le t_0$ and $j$ large, solve \eqref{eq} in $\Dir$. Write $v=v_{j,t}$, $F=F_{j,t}$, $H=H_{j,t}$, and set
$$
 P_{j,a}(t)=\mathcal B_H(v,\eta_a)+\langle F,\eta_a\rangle
                  +\langle F,\eta_a v\rangle .
$$
Multiplication by $\eta_a$ acts boundedly on $\Dir$ by \eqref{hardy}. The middle integral is
absolutely convergent. This map is continuous. At fixed $j$ the changes in $H$ and $F$ with
$t$ are smooth and supported on a fixed compact set. Coercivity gives continuous dependence of
$v$ in $\Dir$ by subtracting the two weak equations. Positivity of $1+v$ on the entire
parameter ball is not required.

Testing \eqref{eq} by $\Phi_a-\eta_a$ gives the useful identity
\begin{align*}
 P_{j,a}(t)
 &=\mathcal B_H(v,\Phi_a)+\langle F,\eta_a\rangle
    +\langle F,\Phi_a-\eta_a\rangle\\
 &\qquad+\langle F,\eta_a v\rangle+
        \langle F,(\Phi_a-\eta_a)v\rangle .
\end{align*}
The last term denotes the continuous bilinear form, without any assertion that the product
belongs to $\Dir$. By \eqref{harmonic} the first term is $o(1)\|dv\|_2$ uniformly in $t$,
since $H\to g$ uniformly and $d\Phi_a\in L^2$. The two linear potential terms sum to $\sum_b
\Mat_{ab}t_b+o(1)$ by \eqref{total} and \eqref{dual}. The remaining terms are bounded by
$C(|t|+o(1))\|dv\|_2$. Consequently, uniformly on this small fixed ball,
\begin{equation}\label{balanceeq}
 |P_j(t)-\Mat t|\le C|t|^2+\epsilon'_j,\qquad \epsilon'_j\to0 .
\end{equation}
In particular the possibly large derivatives of the deformed metrics never enter the linear response.

Let $y_j\to0$ in $\RR^k$. By \eqref{balanceeq} we may choose $b_j\downarrow0$ so slowly
that $\|\Mat^{-1}\|(|y_j|+\epsilon'_j+Cb_j^2)\le b_j$ for all sufficiently large $j$.
Brouwer's fixed point theorem applied to
$t\mapsto \Mat^{-1}(y_j-P_j(t)+\Mat t)$ on $|t|\le b_j$ gives $t_j\to0$ with $P_j(t_j)=y_j$.
Use $y_j=0$ for \eqref{fixedmass}. Apply the preceding section to this selected sequence to
obtain \eqref{new}.

For these solutions integration by parts on $\Omega_L$ gives
$$
 c\int_{S_L^a}\partial_{\mathbf n_H} v_j\dd S_H
 =\mathcal B_H(v_j,\eta_a)+\int_{\Omega_L}\eta_a(1+v_j)R_H\dd V_H .
$$
Here $\mathbf n_H$ is the outward unit normal. The right side tends to $P_{j,a}(t_j)$ as
$L\to\infty$ at fixed $j$, by absolute integrability. The pairing with $\eta_a v_j$ agrees
with the integral, by cutoff approximation in $\Dir$ and dominated convergence. Indeed
$\rho^{-1}v_j\in L^2$ controls the derivative of the cutoff in the energy norm. Replacing the
boundary flux by its Euclidean counterpart costs $O_j(L^{d-2q})$. The mass flux of the
conformal metric differs from that of $H$ by
$$
 -(n-1)p\int_{S_L^a}\partial_r v_j\dd S+O_j(L^{d-2q}).
$$
Indeed the terms omitted are products of a decaying metric or conformal error with a first
derivative. Since $(n-1)p=c$ and $H$ and $g$ have equal mass on each end,
\begin{equation}\label{flux}
 2(n-1)\omega_{n-1}\big(m_a(\widehat g_j)-m_a(g)\big)
      =-P_{j,a}(t_j).
\end{equation}

\subsection{Realization with fixed masses}

\begin{proof}[Completion of the proofs of Theorems~\ref{mass} and~\ref{thm:joint}]
For the choice $y_j=0$, \eqref{flux} gives \eqref{fixedmass} on every end.
Since $t_j\to0$, the argument of Section~\ref{sec:weighted} gives the
prescribed defect along this same sequence. Suppose now that $m$ is
integrable. By Proposition~\ref{prop:joint}, $\|\nabla H_{j,t_j}\|_2$
is bounded. From \eqref{new},
$$
 \|\nabla(\widehat g_j-H_{j,t_j})\|_2
 \le C\big(\|v_j\|_\infty\|\nabla H_{j,t_j}\|_2+\|dv_j\|_2\big)=o(1)
$$
by \eqref{weighted}, \eqref{dual} and coercivity. Thus the energy
measures of $\widehat g_j$ are tight. Testing \eqref{eq:test} by compactly
supported scalar multipliers gives the limit $m\,dV$ locally.
Tightness and uniform approximation on compact sets now give
\eqref{eq:tight} for all bounded continuous tests.

Choose the transverse trace-free measure described at the end of
Section~\ref{sec:weighted}. Its trace density is $4R_g\in L^1$.
Taking $\phi=1$ gives \eqref{eq:total}. Conversely, applying
\eqref{eq:lower} to cutoffs between zero and one tending to one gives
the lower bound for the total energy of any locally uniformly
convergent scalar-flat sequence.
\end{proof}

The same argument also permits variation of the masses. If $R_g$ is
not identically zero under the hypotheses of Theorem~\ref{mass}, let
$\mathbf m_j\to(m_a(g))_{a=1}^k$ be arbitrary. Use
$$
 y_{j,a}=-2(n-1)\omega_{n-1}\big((\mathbf m_j)_a-m_a(g)\big).
$$
Then \eqref{flux} realizes $\mathbf m_j$ for all sufficiently large $j$
with the prescribed defect and the same weighted convergence, including
$q=d$. We impose no independent rate of convergence in this assertion.

\section{Geometric consequences}\label{sec:consequences}

\subsection{Directional energy}

\begin{corollary}\label{cor:direction}
Let $g$ be a smooth metric with $R_g\ge0$. Every even positive Radon measure $\mu$ on $S^*M$ with
$\pi_*\mu=4R_g\,dV$ is the trace of the microlocal defect of a minimizing sequence satisfying
\eqref{eq:relative}.
\end{corollary}

\begin{proof}
The complex dimension of $\TT_\xi$ is $d_T=\frac{n(n-1)}{2}-1>0$.
Take $d\nu=\frac{1}{d_T}P_\xi\,d\mu$.
The projection is real and even. Thus \eqref{eq:real} and \eqref{eq:budget} hold, and
Theorem~\ref{thm:main} applies.
\end{proof}

For example, taking $\mu$ to be $4R_g\,dV$ times normalized spherical
measure in each fiber realizes the minimum with isotropic directional energy.

The angular measure alone does not record the relative phase of two polarizations. For example, on a
small open set where $R_g>0$ choose a smooth unit covector $\xi$ and two real orthonormal sections
$B_1,B_2$ of $\TT_\xi$. Set
$$
 A_\pm=\frac{B_1\pm iB_2}{\sqrt{2}},\qquad
 d\nu_\pm=4R_g\,\mathcal A(\xi,A_\pm)\,dV .
$$
Extend both measures in the same way outside the set, for instance by the choice in
Corollary~\ref{cor:direction} with uniform angular distribution. Theorem~\ref{thm:main} realizes
both by minimizing sequences. The two measures have the same trace. Even the full weak limits of the
pointwise tensor squares $(\nabla g_j)^{\otimes2}$ agree, since integration over the two directions
retains only $\Re(A_\pm A_\pm^*)$. The imaginary parts at the positive direction have opposite
signs. A matrix symbol supported near that direction distinguishes the two limits.

\subsection{Ricci curvature at minimum energy}

For any scalar-flat sequence converging locally uniformly to $g$ with locally bounded
$L^2$ energy, the connection differences in \eqref{eq:conn} converge weakly to zero
in $L^2_{\loc}$. Their derivatives therefore vanish in distributions, and
$\mathcal Q(C)-\mathcal Q(L)\to0$ in $L^1_{\loc}$. Along indices generating $\nu$, the limit of $\mathcal Q(L)$
is obtained by testing the real quadratic form against $I_\xi\,d\nu\,I_\xi^*$.
More explicitly, one takes columns of the positive square root of the density of $\nu$
with respect to its trace and sums the form evaluated on the real and imaginary parts
of each column, with the derivative slot $\xi$.

\begin{proof}[Proof of Theorem~\ref{thm:ricci}]
\firststep We identify the convex set. By Proposition~\ref{prop:necessary}, after extraction a
minimizing sequence has transverse trace-free measure and $\mu=\tr\nu$ satisfies
$\pi_*\mu=4R_g\,dV$. Disintegrate $\mu$ over $dV$, writing $d\mu=d\mu_x\,dV$.
For real $B\in\TT_\xi$ and $D=I_\xi B$,
$$
 L^p_{ij}=\frac{1}{2}(\xi_i B_j{}^p+\xi_j B_i{}^p-\xi^p B_{ij}),\qquad
 \mathcal Q(L)=\frac{1}{2}B^2-\frac{1}{4}|B|^2\xi^{\otimes2}.
$$
Indeed in a frame with $\xi=e^1$, the only possibly nonzero entries are
$L^a_{1b}=L^a_{b1}=\frac{1}{2}B_{ab}$ and $L^1_{ab}=-\frac{1}{2}B_{ab}$ for $a,b>1$.
The trace $L^p_{pi}$ vanishes. Contracting the other product gives the displayed formula.
For $R_g>0$ the total weight of the real polarizations, counted with their squared lengths,
is $4R_g(x)$ for almost every $x$. Normalizing their lengths gives precisely a
barycenter of \eqref{eq:convex} multiplied by $R_g$. On $\{R_g=0\}$ the conditional
measure vanishes almost everywhere. This proves necessity in \eqref{eq:ricmin}.

\step{2} We realize a measurable $Q$ as in \eqref{eq:ricmin}. Choose an orthonormal
coframe on each piece of a countable Borel partition subordinate to coordinate charts.
Write $D_0=\frac{n(n+1)}{2}$, and let $K$ be the compact space of pairs $(\xi,B)$ in
\eqref{eq:convex}. Since all generators have trace one, they lie in an affine hyperplane of
dimension $D_0-1$ inside $\Sym^2(\RR^n)^*$, and by Carath\'eodory's theorem the map
$$
 (t,(\xi_i,B_i)_{i=1}^{D_0})\longmapsto
 \sum_{i=1}^{D_0} t_i(2B_i^2-\xi_i^{\otimes2})
$$
from the product of the probability simplex and $K^{D_0}$ has image $\mathcal C_n$.
It has a Borel right inverse. Indeed, cover the compact parameter space at each stage $k$
by finitely many closed sets of diameter at most $2^{-k}$. Starting with the whole space,
intersect the retained set with the first member of the next cover for which the image of
the intersection still contains the prescribed matrix. At any finite stage the possible
images are compact and finite in number, so the choices are Borel. The nested intersections
determine a single point, a limit of Borel simple functions obtained by picking one point
in each possible retained set.

Using a Borel representative of $Q$, take the resulting measurable parameters and set
$$
 d\nu=4R_g\sum_{i=1}^{D_0}t_i\,\mathcal A(\xi_i,B_i)\dd V .
$$
Theorem~\ref{thm:main} realizes this measure by a minimizing sequence with
\eqref{eq:relative}. The quadratic formula in Step~1 gives \eqref{eq:ricmin} along the
full sequence. Here the trace density is $4R_g$. Under the hypotheses
of Theorem~\ref{mass}, Theorem~\ref{thm:joint} gives the same measure
and hence the same Ricci limit with \eqref{fixedmass} and \eqref{eq:tight}.

\step{3} We compute the support function. The spectrum of a generator consists of
$-1$ and $2b_i^2$, where $b$ is the list of eigenvalues of $B$ on $\xi^\perp$.
The squares of the entries of the transition matrix between two orthonormal eigenbases
form a doubly stochastic matrix. By Birkhoff's theorem and the rearrangement inequality
the largest pairing with $S$ puts $-1$ at $\lambda_n$ and orders the remaining eigenvalues
decreasingly. Equality is attained in an eigenbasis of $S$, since every permutation of $b$
is allowed. This proves \eqref{eq:support}.

In dimension three the two tangential eigenvalues of $B$ are opposites, so
$B^2=\frac{|B|^2}{2}(g-\xi^{\otimes2})$. Thus
$\mathcal C_3$ is the convex hull of $g-2\xi^{\otimes2}$, which gives
\eqref{eq:ricclass} by spectral decomposition. For a subsequence generating $\nu$,
the tensor $T$ is given by
\begin{equation}\label{eq:T}
 T(x)=\frac{1}{4}\int_{S_x^*M}\xi^{\otimes2}\dd\mu_x(\xi),
 \qquad \mu=\tr\nu .
\end{equation}
Indeed, the integrand in Step~1 for a unit polarization is
$\frac{1}{4}(g-2\xi^{\otimes2})$.
\end{proof}

In dimension three, fix a measurable unit covector field $e$. The choices
$T=\frac{R_g}{3}g$ and $T=R_g e^{\otimes2}$ give, respectively,
$$
 \Ric_g+\frac{R_g}{3}g,\qquad \Ric_g+R_g(g-2e^{\otimes2}).
$$
Indeed, write $d\sigma_x$ for normalized spherical measure on $S_x^*M$.
Apply Corollary~\ref{cor:direction} with conditional measures
$$
 4R_g(x)\,d\sigma_x,\qquad 2R_g(x)(\delta_{e(x)}+\delta_{-e(x)}).
$$
Their second moments in \eqref{eq:T} follow from rotational invariance
and direct evaluation, respectively. Wherever $R_g>0$ the two Ricci
limits differ. Under the hypotheses of Theorem~\ref{mass}, both
sequences can have the same masses at every step and the same limiting
total energy by Theorem~\ref{thm:joint}.

In dimension four the trace and the extreme eigenvalue bounds do not suffice.
Since $\sum b_i=0$ and $|b|=1$, Cauchy--Schwarz gives $b_i^2\le\frac{2}{3}$.
Thus every $Q\in\mathcal C_4$ satisfies $-\Id\le Q\le\frac{4}{3}\Id$ in an orthonormal
basis. The matrix $Q=\operatorname{diag}(\frac{4}{3},\frac{2}{3},0,-1)$ has trace one
and satisfies both bounds. Take $S=\operatorname{diag}(2,1,0,0)$. In the orthonormal basis
$\frac{1}{\sqrt{2}}(1,-1,0)$, $\frac{1}{\sqrt{6}}(1,1,-2)$ of $\sum b_i=0$, the
compression of $\operatorname{diag}(2,1,0)$ has diagonal entries $\frac{3}{2},\frac{1}{2}$
and off-diagonal entry $\frac{1}{\sqrt{12}}$. Hence \eqref{eq:support} gives
$$
 \max_{Q'\in\mathcal C_4}\tr(SQ')=2+\frac{2}{\sqrt{3}}<\frac{10}{3}=\tr(SQ).
$$
Thus $Q\notin\mathcal C_4$.

\subsection{Excess energy and Ricci curvature}

\begin{proposition}\label{prop:generalric}
Let $g$ be a smooth metric with $R_g\ge0$. Among locally uniformly convergent scalar-flat approximations to
$g$ with locally uniformly bounded first derivatives, the possible distributional limits of the
covariant Ricci tensors are
\begin{equation}\label{eq:anyric}
 \Ric_g+\frac{R_g}{n}g+\sqrt{R_g}\,Z,\qquad
 Z\in L^\infty_{\loc}(\Sym^2T^*M),\qquad \tr_g Z=0 .
\end{equation}
They can all be realized with \eqref{eq:relative}, and under the hypotheses
of Theorem~\ref{mass} also with weighted convergence and \eqref{fixedmass}.
In dimension three, for a sequence with defect
$\nu$ and density $m$ in \eqref{eq:budget}, its limit $\Ric_g+Q_*$ satisfies
\begin{equation}\label{eq:sharp}
 |Q_*-(R_g g-2T)|\le\frac{1}{\sqrt{2}}\sqrt{R_g(m-4R_g)}
\end{equation}
almost everywhere for some $T\ge0$ with $\tr_g T=R_g$. The constant is optimal even
when $T$ may be chosen to minimize the left-hand side pointwise.
\end{proposition}

\begin{proof}
For a real polarization \eqref{eq:split}, $L$ acquires the additional term
$\xi_i\xi_j(v^p+\frac{a}{2}\xi^p)$. Its pure quadratic contribution to $\mathcal Q$ vanishes. The trace
$L^p_{p\ell}=\frac{a}{2}\xi_\ell$ gives a mixed term $-\frac{a}{4}B$, and the other product gives
$\frac{1}{2}\xi\odot(Bv)$. Hence
\begin{equation}\label{eq:qform}
 \mathcal Q(L)=\frac{1}{2}B^2-\frac{1}{4}|B|^2\xi^{\otimes2}
                 -\frac{a}{4}B+\frac{1}{2}\xi\odot(Bv).
\end{equation}
The trace is $\frac{1}{4}|B|^2$. The first two terms contribute at most $3R_g$ in norm
after integration since $|B^2|\le |B|^2$. The last two terms are orthogonal and satisfy
$|Bv|\le|B||v|$, so their sum has squared norm
$\frac{a^2}{16}|B|^2+\frac{1}{2}|Bv|^2\le\frac{1}{4}|B|^2(a^2+2|v|^2)$.
By \eqref{eq:budget} the integrals of $|B|^2$ and $a^2+2|v|^2$ over the real polarizations
are $4R_g$ and $m-4R_g$, respectively. Cauchy--Schwarz bounds the mixed contribution by
$\sqrt{R_g(m-4R_g)}$. Thus $Q_*-\frac{R_g}{n}g$ is trace-free and, after division by
$\sqrt{R_g}$ on $\{R_g>0\}$, locally bounded. It vanishes where $R_g=0$. This proves the
necessity of \eqref{eq:anyric}.

For sufficiency choose $N=\frac{n(n+1)}{2}-1$ real unit trace-free symmetric matrices
$E_1,\ldots,E_N$ forming a basis in a measurable orthonormal coframe. Use the normalized
differences of consecutive diagonal matrix units and the normalized symmetric off-diagonal
matrices. For each $E_i$ choose a coordinate covector $\xi_i$ perpendicular to its
supporting two-plane. Put
$$
 B_i=2\sqrt{\frac{R_g}{N}}E_i,\qquad v_i=0 .
$$
Let $Q_0$ be the sum of the first two terms in \eqref{eq:qform} for these polarizations. It has
trace $R_g$. At points where $R_g>0$, solve
$$
 -\frac{1}{4}\sum_i a_i B_i=\frac{R_g}{n}g+\sqrt{R_g}\,Z-Q_0 .
$$
The right-hand side is trace-free. Dividing by $\sqrt{R_g}$ before solving in this fixed
basis gives $|a_i|\le C_n(\sqrt{R_g}+|Z|)$. Set $a_i=0$ on the zero set of $R_g$.
The sum of the atoms \eqref{eq:atom} with $A_i=B_i+a_i\xi_i^{\otimes2}$, multiplied by $dV$,
satisfies \eqref{eq:real}--\eqref{eq:budget}. Theorem~\ref{thm:main} and \eqref{eq:qform}
give the required sequence. For the assertion on the ends, apply
Theorem~\ref{thm:joint} to these same atoms. Here $Z$ need only be locally
bounded. If $\int_M m\dd V=\infty$, testing on compact sets shows that
the total energies tend to infinity, although each is finite for $2q>d$.

In dimension three take $T$ in \eqref{eq:T} with $\mu=\tr(P_\xi\,d\nu\,P_\xi)$.
The first two terms of \eqref{eq:qform} integrate to $R_g g-2T$. The remaining terms
are orthogonal and $|Bv|^2=\frac{|B|^2}{2}|v|^2$, so
$$
 \left|-\frac{a}{4}B+\frac{1}{2}\xi\odot(Bv)\right|^2
 =|B|^2\left(\frac{a^2}{16}+\frac{|v|^2}{4}\right)
 \le\frac{|B|^2}{8}(a^2+2|v|^2).
$$
Integrating and applying Cauchy--Schwarz gives \eqref{eq:sharp}.

On the round three-sphere choose an orthonormal coframe measurably, put $R=R_g$,
and for $t>0$ set
$$
 \xi=e^1,\quad B=\sqrt{2R}\operatorname{diag}(0,1,-1),\quad
 v=t\sqrt R\,e^2,\quad A=B+\xi\odot v .
$$
Theorem~\ref{thm:main} realizes $\mathcal A(\xi,A)\,dV$. Here $m-4R=2t^2R$ and
the mixed term has norm $tR$. Equality holds for $T_0=R\xi^{\otimes2}$.
For every positive semidefinite $T$ of trace $R$, $|T-T_0|^2\le 2R^2$ since
$\tr(TT_0)\ge0$. Thus the left-hand side of \eqref{eq:sharp} is at least $(t-2\sqrt{2})R$. Since
$\sqrt{R(m-4R)}=\sqrt{2}\,tR$, dividing by $\sqrt{R(m-4R)}$ and letting $t\to\infty$ shows that
the constant $\frac{1}{\sqrt{2}}$ is optimal.
\end{proof}

Finally, the trace of the Ricci tensor gives a quantitative estimate under a local energy bound.
Suppose $R_{g_j}=0$, $g_j\to g$ locally uniformly and $\nabla g_j$ is bounded in
$L^2_{\loc}$. By \eqref{eq:traceQ} and \eqref{eq:quadratic}, the sum of $\tr_g\mathcal Q(L_j)$ and the scalar
quadratic terms equals $\frac{1}{2}\pair{\tau_j}{b_j-\tau_j}$, which tends to zero in $\dist(M)$
by \eqref{eq:trace}. Because $V_j\rightharpoonup0$ in $L^2_{\loc}$, we have
$\divg_g V_j\to0$ in $\dist(M)$, so \eqref{eq:quadratic} yields $\tr_g\mathcal Q(L_j)\to R_g$ in
$\dist(M)$. Similarly, taking the $g$-trace of \eqref{eq:conn} and noting that
$g^{ab}(C_j)^p{}_{ab}-g^{ap}(C_j)^b{}_{ab}\rightharpoonup0$ in $L^2_{\loc}$ and
$\mathcal Q(C_j)-\mathcal Q(L_j)\to0$ in $L^1_{\loc}$, we obtain $\tr_g\Ric_{g_j}\to 2R_g$ in
$\dist(M)$. Subtracting $\tr_{g_j}\Ric_{g_j}=0$ gives, for
$0\le\phi\in C_c^\infty(M)$ and $K=\supp\phi$,
$$
 \liminf_{j\to\infty}\left(
 \|g_j^{-1}-g^{-1}\|_{L^\infty(K)}
 \int_M\phi|\Ric_{g_j}|_g\dd V\right)\ge 2\int_M\phi R_g\dd V .
$$

In particular, if $\int_M\phi R_g\dd V>0$, then
$\int_M\phi|\Ric_{g_j}|_g\dd V\to\infty$.

\section{Energy on translated cylinder segments}\label{sec:af}

In the mass range the minimizing sequences of Theorem~\ref{mass}
have tight energy measures. A conformal change of the background on
the same manifold gives a different behavior. Under the weakest end
condition of the introduction the sharp bound can be attained on
all escaping segments at once, but the energy on each end is infinite.

\begin{proposition}\label{prop:cyl}
Suppose $g\in\mathcal G_0$ and $R_g\ge0$.

\begin{enumerate}
\renewcommand{\theenumi}{\roman{enumi}}
\renewcommand{\labelenumi}{\textup{(\theenumi)}}
\item\label{part:cyl}
There exists a complete metric $h$ conformal to $g$ such that
$$
 \inf_M R_h>0,\qquad h=r^{-2}g\quad\text{far out on each end}.
$$
If $R_g>0$ everywhere, $h$ may be taken to be a constant multiple of
$g$ on the compact core.
\item\label{prop:escape}
Fix any such $h$. On each end put $A_T=\{e^T<r<e^{T+1}\}$.
If $R_{\gamma_j}=0$ and $\sup_M|\gamma_j-h|_h\to0$, then for every
$T_j\to\infty$,
\begin{equation}\label{eq:slab}
 \liminf_{j\to\infty}\int_{A_{T_j}}|\nabla^h\gamma_j|_h^2\dd V_h
 \ge 4(n-1)(n-2)\vol(S^{n-1}).
\end{equation}
A single sequence of complete scalar-flat metrics converging uniformly
in relative norm to $h$ attains this bound as a limit on every end
for every choice of $T_j$.
\end{enumerate}
\end{proposition}

\subsection{A conformal change at infinity}

\begin{proof}[Proof of Proposition~\ref{prop:cyl}\textup{(\ref{part:cyl})}]
Put $a=\frac{n-2}{2}$. Since
$|dr|_g^2=1+o(1)$ and $r\Delta_g r=n-1+o(1)$, choose $A$ so large that
$r\Delta_g r-(a+1)|dr|_g^2\ge\frac{a}{2}$ for $r\ge A$ on all ends.
Take a smooth nondecreasing cutoff $\chi$ equal to zero for $r\le A$
and one for $r\ge2A$. The function
$$
 u(r)=a\int_r^\infty\chi(s)s^{-a-1}\dd s
$$
extends by the same positive constant over the compact core. On each end
$$
 -\Delta_g u=ar^{-a-2}
 \left[r\chi'|dr|_g^2+\chi\big(r\Delta_g r-(a+1)|dr|_g^2\big)\right]\ge0 .
$$
Thus $h'=u^{\frac{4}{n-2}}g$ has nonnegative scalar curvature, strictly
positive wherever $R_g>0$. On $r\ge2A$ we have $u=r^{-a}$ and
$$
 R_{h'}=u^{-\frac{n+2}{n-2}}(-c_n\Delta_g u+R_gu)
 \ge\frac{c_na^2}{2}=\frac{(n-1)(n-2)}{2}.
$$
There $h'=r^{-2}g$ is uniformly equivalent to
$d(\log r)^2+g_{S^{n-1}}$, so it is complete at infinity. If $R_g>0$
take $h=h'$ by compactness of the remainder.

In general solve $-\Delta_{h'}v=1$ with zero Dirichlet data on the
compact domain cut off at $r=4A$. Multiply $v$ by a smooth cutoff equal
to one up to $r=3A$ and zero near the boundary, and extend the product
by zero to obtain $v_0$. For small $\lambda>0$ the function
$1+\lambda v_0$ is positive. On the core up to $r=3A$ its conformal
Laplacian is at least $c_n\lambda$, and on the compact transition
annuli it stays positive by the preceding strict bound. Consequently
$h=(1+\lambda v_0)^{\frac{4}{n-2}}h'$ has the required properties.
\end{proof}

For comparison, Wang and Zhu \cite[Theorem~1.1]{WZ} obtain a complete
metric of uniformly positive scalar curvature from $R_g>0$ and
$\liminf_{x\to\infty}d_g(o,x)^2R_g(x)>\frac{n-1}{n}$.
Here the geometry of the ends replaces this lower decay bound.
The scalar curvature lower bound for $h$ may depend on $g$. A constant
rescaling realizes any prescribed positive lower bound if we allow
the radius of the limiting cylinders to change. The new metric is
asymptotically cylindrical in $C^1$. A uniform positive lower bound for scalar
curvature rules out $\mathcal G_0$ asymptotics. By \eqref{ann} at $q=0$, the mean scalar curvature on
$\{T<r<2T\}$ for a metric in $\mathcal G_0$ with $R_g\ge0$ is
$o(T^{-2})$, since the volume is comparable to $T^n$. In particular
such a metric cannot have a uniform positive scalar curvature bound.

If in addition $r^2\partial^2g_{ij}=o(1)$, the coordinate curvature
formula gives $r^2R_g=o(1)$ pointwise. In these coordinates $r$ is
comparable to $d_g(o,x)$ at infinity.

\subsection{Energy on moving cylinders}

\begin{proof}[Proof of Proposition~\ref{prop:cyl}\textup{(\ref{prop:escape})}]
Fix an end and recall that $A_T$ has unit width in the coordinate $\log r$.
On $Z=(-2,3)\times S^{n-1}$ set $h_0=dt^2+g_{S^{n-1}}$ and
$\Psi_T(t,\omega)=e^{T+t}\omega$ in the end chart. Then
$h_T=\Psi_T^*h\to h_0$ in $C^1(\ol Z)$ by \eqref{eq:AF}.
In particular $\Psi_{T_j}^*\gamma_j\to h_0$ uniformly. If the lower limit in \eqref{eq:slab} is finite,
take a subsequence realizing it. On $(0,1)\times S^{n-1}$ we may replace $h_{T_j}$
by $h_0$ in the energy there at a cost $o(1)$. Indeed the connections
differ by $o(1)$ in the uniform norm, the tensors being differentiated
are bounded, and the norms and densities have ratios tending to one.
Applying Theorem~\ref{thm:energy} with cutoffs increasing to one on this
open slab gives \eqref{eq:slab}, since $R_{h_0}=(n-1)(n-2)$.

For equality we need uniform control of the errors in the construction
of Theorem~\ref{thm:global} with background $h$. Choose its square
partition with bounded multiplicity, using translates of a fixed finite
cover of a unit cylinder on each end and finitely many additional charts
on the core. Write $H$ for the selected intermediate metric at scale
$\delta$ before the final conformal correction. The pointwise estimates
in that proof give, with constants independent of position and scale,
\begin{align*}
 |\nabla^h H|_h&\le C(1+\sqrt{R_h}),\\
 |\divg_h H|_h+|d\tr_h H|_h&\le C\delta(1+\sqrt{R_h}).
\end{align*}
Indeed $\sum_\ell |f_{\ell,s}|\le C\sqrt{k_{\delta,s}}$ by bounded
multiplicity and $k_{\delta,s}\le R_h+2\delta$. All intermediate
metrics are uniformly comparable with $h$, and the derivative errors
sum to at most $\delta$.

For any fixed nonnegative $\zeta\in C_c^\infty(Z)$ we have
$$
 \int_Z\zeta R_{h_T}\dd V_{h_T}\longrightarrow
 \int_Z\zeta R_{h_0}\dd V_{h_0}.
$$
This follows by contracting \eqref{eq:conn} with $h_T^{-1}$ relative
to $h_0$ and integrating the two derivative terms once by parts.
The connection difference tends uniformly to zero, as do the first
covariant derivatives of the inverse metric and volume ratio.
Positivity of $R_h$ thus gives a uniform integral bound on each translated
compact subcylinder.

For the correcting factor $u$ we have $|1-u|+|R_H|\le C\delta$ by
\eqref{eq:path} and \eqref{eq:u}. Transport a fixed cutoff on $Z$ to
the end and denote it by $\eta$. Testing the equation for $u$ with
$\eta^2(u-1)$ and absorbing the mixed term gives
$$
 \int \eta^2|du|_H^2\dd V_H
 \le C\delta^2\int(\eta^2+|d\eta|_H^2)\dd V_H\le C_\eta\delta^2 .
$$
The last constant is independent of $T$. Choose the approximations
$\gamma_j=u_j^{\frac{4}{n-2}}H_j$ at scales $\delta_j\downarrow0$ as
in Theorem~\ref{thm:global}, and set $\Gamma_{j,T}=\Psi_T^*\gamma_j$.
Taking $\eta=1$ over the translate of $K\Subset Z$ and using the product
rule gives, for every sufficiently large $T$, uniformly in $j$,
\begin{align*}
 \|\nabla^{h_T}\Gamma_{j,T}\|_{L^2(K,h_T)}&\le C_K,\\
 \|\divg_{h_T}\Gamma_{j,T}\|_{L^2(K,h_T)}
  +\|d\tr_{h_T}\Gamma_{j,T}\|_{L^2(K,h_T)}&\le C_K\delta_j .
\end{align*}
Replacing $h_T$ by $h_0$ in either contraction costs at most
$C_K\|h_T-h_0\|_{C^1(\ol Z)}$ in $L^2(K,h_0)$ by the first bound and
uniform metric comparison. Thus \eqref{eq:tt} holds for $\Gamma_{j,T_j}$
relative to $h_0$ for every $T_j\to\infty$.
The equality criterion in Theorem~\ref{thm:energy} now yields convergence
of the energy measures to $4R_{h_0}\,dV_{h_0}$ on $Z$. The boundary of
the unit slab has zero limiting mass. Approximating its indicator from
above and below and reverting to $h_{T_j}$ proves equality.
\end{proof}

In particular, every scalar-flat metric sufficiently close to $h$ in
uniform relative norm has infinite first derivative energy relative to
$h$ on each end. Otherwise, since there are finitely many ends, a
subsequence of approximations would have finite energy on one fixed end.
On that end we could choose slabs $A_{T_j}$ with $T_j\ge j$ and energy
less than $\frac{1}{j}$, contrary to \eqref{eq:slab}.

\vspace{0.3cm}


\noindent\textbf{Data Availability Statement}
Data sharing is not applicable to this article because no datasets were generated or analyzed during the current study.

\noindent\textbf{Conflict of interest} The authors declare that they have no conflict of interest.

\noindent\textbf{Code availability}
Not applicable.

\smallskip
\noindent\textbf{AI Assistance Statement.}
ChatGPT was used interactively in the preparation and
revision of this manuscript. The authors take full responsibility
for the mathematical statements, proofs, and exposition.


\begin{thebibliography}{HL24a}
\raggedright\setlength{\itemsep}{2pt}\setlength{\parskip}{0pt}\setlength{\parsep}{0pt}

\bibitem[ART25]{ART}
F. Aliouane, L. Rifford and M. Theilli\`ere,
Almost prescribing scalar curvature by mixed convex integration,
\href{https://arxiv.org/abs/2505.08384}{arXiv:2505.08384} (2025).

\bibitem[AEL17]{AEL}
N. Antoni\'c, M. Erceg and M. Lazar,
\href{https://doi.org/10.1016/j.jfa.2017.01.006}{Localisation principle for one-scale $H$-measures},
\emph{J. Funct. Anal.} \textbf{272} (2017), no.~8, 3410--3454.

\bibitem[Ar57]{Aronszajn}
N. Aronszajn,
\href{https://sites.math.washington.edu/~blwilson/Nodal/Aronszajn.pdf}{A unique continuation theorem for solutions of elliptic partial differential equations or inequalities of second order},
\emph{J. Math. Pures Appl.} (9) \textbf{36} (1957), 235--249.

\bibitem[Ba16]{Bamler}
R. H. Bamler, A Ricci flow proof of a result by Gromov on lower bounds for scalar curvature,
\emph{Math. Res. Lett.} \textbf{23} (2016), no.~2, 325--337.

\bibitem[B87]{B87}
A. L. Besse, \emph{Einstein Manifolds}, Springer-Verlag, Berlin, 1987.

\bibitem[BM11]{BM}
S. Brendle and F. C. Marques,
Scalar curvature rigidity of geodesic balls in $S^n$,
\emph{J. Differential Geom.} \textbf{88} (2011), no.~3, 379--394.

\bibitem[Bu89]{Burnett}
G. A. Burnett, The high-frequency limit in general relativity,
\emph{J. Math. Phys.} \textbf{30} (1989), no.~1, 90--96.

\bibitem[DM18]{DM}
J. Dilts and D. Maxwell, Yamabe classification and prescribed scalar curvature in
the asymptotically Euclidean setting, \emph{Comm. Anal. Geom.} \textbf{26} (2018),
no.~5, 1127--1168.

\bibitem[G\'e91]{Gerard}
P. G\'erard, Microlocal defect measures,
\emph{Comm. Partial Differential Equations} \textbf{16} (1991), no.~11, 1761--1794.

\bibitem[GT01]{GT}
D. Gilbarg and N. S. Trudinger,
\emph{Elliptic Partial Differential Equations of Second Order},
reprint of the 1998 edition, Classics in Mathematics, Springer, Berlin, 2001.

\bibitem[Gr14]{Gromov}
M. Gromov, Dirac and Plateau billiards in domains with corners,
\emph{Cent. Eur. J. Math.} \textbf{12} (2014), no.~8, 1109--1156.

\bibitem[H\"o07]{Hormander}
L. H\"ormander, \emph{The Analysis of Linear Partial Differential Operators III.
Pseudo-Differential Operators}, Classics in Mathematics, Springer, Berlin, 2007.

\bibitem[HL24a]{HL}
C. Huneau and J. Luk, High-frequency solutions to the Einstein equations,
\emph{Class. Quantum Grav.} \textbf{41} (2024), no.~14, 143002.

\bibitem[HL24b]{HLwave}
C. Huneau and J. Luk, Burnett's conjecture in generalized wave coordinates,
\href{https://arxiv.org/abs/2403.03470}{arXiv:2403.03470} (2024).

\bibitem[JL19]{JL}
J. L. Jauregui and D. A. Lee,
\href{https://doi.org/10.1515/crelle-2017-0007}{Lower semicontinuity of mass under $C^0$ convergence and Huisken's isoperimetric mass},
\emph{J. Reine Angew. Math.} \textbf{756} (2019), 227--257.

\bibitem[Ka82]{Kazdan}
J. L. Kazdan, \href{https://doi.org/10.1007/BF01456220}{Deformation to positive scalar curvature on complete manifolds},
\emph{Math. Ann.} \textbf{261} (1982), no.~2, 227--234.

\bibitem[LL15]{Lee}
D. A. Lee and P. G. LeFloch, The positive mass theorem for manifolds with distributional curvature,
\emph{Comm. Math. Phys.} \textbf{339} (2015), no.~1, 99--120.

\bibitem[LLU23]{LLU}
D. A. Lee, M. Lesourd and R. Unger,
\href{https://doi.org/10.1007/s00526-023-02516-4}{Density and positive mass theorems for incomplete manifolds},
\emph{Calc. Var. Partial Differential Equations} \textbf{62} (2023), Paper No.~194.

\bibitem[LS20]{LS}
E. Lenzmann and A. Schikorra,
\href{https://doi.org/10.1016/j.na.2018.10.017}{Sharp commutator estimates via harmonic extensions},
\emph{Nonlinear Anal.} \textbf{193} (2020), Paper No.~111375.

\bibitem[Lo94]{Negative}
J. Lohkamp, Metrics of negative Ricci curvature,
\emph{Ann. of Math.} (2) \textbf{140} (1994), no.~3, 655--683.

\bibitem[Lo99]{Lohkamp}
J. Lohkamp, Scalar curvature and hammocks,
\emph{Math. Ann.} \textbf{313} (1999), no.~3, 385--407.

\bibitem[Ma19]{Ma}
L. Ma, \href{https://doi.org/10.1007/s00526-018-1470-3}{Yamabe flow and metrics of constant scalar curvature on a complete manifold},
\emph{Calc. Var. Partial Differential Equations} \textbf{58} (2019), no.~1, Paper No.~30.

\bibitem[Ma20]{MaPoisson}
L. Ma, Yamabe metrics, fine solutions to the Yamabe flow, and local $L^1$-stability,
\href{https://arxiv.org/abs/2012.13069}{arXiv:2012.13069} (2020).

\bibitem[Ta90]{Tartar}
L. Tartar, $H$-measures, a new approach for studying homogenisation, oscillations and concentration
effects in partial differential equations,
\emph{Proc. Roy. Soc. Edinburgh Sect. A} \textbf{115} (1990), nos.~3--4, 193--230.

\bibitem[To23]{Touati}
A. Touati, High-frequency solutions to the constraint equations,
\emph{Comm. Math. Phys.} \textbf{402} (2023), no.~1, 97--140.

\bibitem[Wa26]{Wan}
J. Wan, Scalar curvature flexibility in the Riemannian Burnett compactness class,
\href{https://arxiv.org/abs/2608.08707v1}{arXiv:2608.08707v1} (2026).

\bibitem[WZ26]{WZ}
Z. Wang and J. Zhu, Uniform positive scalar curvature from supercritical quadratic decay,
\href{https://arxiv.org/abs/2610.05933}{arXiv:2610.05933} (2026).

\end{thebibliography}
\end{document}